\documentclass[11pt]{article}

\usepackage[a4paper,margin=1in]{geometry}
\usepackage{amsmath,amssymb,amsthm,mathtools}
\usepackage{enumitem}
\usepackage{booktabs}
\usepackage{microtype}
\usepackage{etoolbox}
\usepackage{multicol}
\usepackage{xcolor}
\usepackage[colorlinks=true,linkcolor=blue!55!black,citecolor=blue!55!black,
            urlcolor=blue!55!black]{hyperref}

\numberwithin{equation}{section}
\setlist{nosep}

\newtheorem{theorem}{Theorem}[section]
\newtheorem{proposition}{Proposition}[section]
\newtheorem{lemma}{Lemma}[section]
\newtheorem{corollary}{Corollary}[section]
\theoremstyle{definition}
\newtheorem{definition}{Definition}[section]
\newtheorem{example}{Example}[section]
\theoremstyle{plain}
\newtheorem{trackingexample}[example]{Example}
\newtheorem{trackingcontinuation}{Example}

\theoremstyle{remark}
\newtheorem{remark}{Remark}[section]
\newtheorem{assumption}{Assumption}[section]
\newcommand{\R}{\mathbb R}
\newcommand{\E}{\mathbb E}
\newcommand{\dd}{\,\mathrm d}

\newcommand{\cR}{\mathcal R}

\title{\vspace{-1.7em}Coalitional Robustness in Mean-Field Games. \\Part II: Finite-Player Games and the Mean-Field Limit}

\begingroup
\renewcommand{\author}[2][]{\gdef\authorname{#2}}
\newcommand{\address}[1]{\gdef\authoraddress{#1}}
\newcommand{\email}[1]{\gdef\authoremail{#1}}
\renewcommand{\thanks}[1]{\gdef\authorfunding{#1}}

\author[A.\ Cohen]{Asaf Cohen}
\address{A.\ Cohen,
	Department of Mathematics, University of Michigan,
	530 Church St, Ann Arbor, MI 48109, USA}
\email{asafc@umich.edu}
\thanks{A. Cohen acknowledges the support of the U.S. National Science Foundation, Grant DMS-2505998.}
\endgroup

\author{\authorname\thanks{\authoraddress\quad
  \href{mailto:\authoremail}{\texttt{\authoremail}}\newline
  \authorfunding}}
\hypersetup{pdfauthor={\authorname},pdftitle={Coalitional Robustness in Mean-Field Games. Part II: Finite-Player Games and the Mean-Field Limit}}
\date{\today\vspace{-1.45em}}

\newcommand{\trackingcase}[1]{Case~\ref{case:tracking-#1}}
\begin{document}
\begingroup
\renewcommand{\textasteriskcentered}{\ensuremath{\ast}}
\maketitle
\endgroup

\begin{abstract}
We consider a linear--quadratic stochastic differential game in which
each of $N$ players tracks a positive multiple of the empirical mean
of the states. We are interested in the largest fraction of the
population such that no coalition of this size or smaller can
profitably deviate from a Nash equilibrium. We refer to this fraction
as the robustness radius.

Using the spectral characterization in Part~I~\cite{CohenI}, we
establish rates of convergence of the equilibrium states and controls
to their mean-field counterparts whenever the mean-field Nash
equilibrium is unique. The robustness radii, however, need not
converge. Under uniformly nondegenerate private noise, any two
players can lower both of their expected costs without observing
one another. Thus, for all sufficiently large $N$, the radius is
$1/N$, even when no coalition can profit in the continuum.

We quantify the maximal gain per coalition member and compare the
radii when a deviation must yield a gain exceeding a given tolerance.
When the zero-tolerance continuum radius $R_*$ is positive, the
finite-player radius equals $\lfloor NR_*\rfloor/N$ for all
sufficiently large $N$ whenever the tolerance $\delta_N$ satisfies
$\delta_N\to0$ and $N^2\delta_N\to\infty$. Under the same noise
assumption, we show that $N^{-2}$ is the critical tolerance scale
and characterize the limiting radius at this scale. When the
zero-tolerance continuum radius vanishes, convergence holds for
any vanishing tolerance, and we obtain an $O(N^{-1})$ bound on
the difference between the radii, uniformly over small common
tolerances. We also quantify how far a profitable coalition can
move the empirical mean.
\end{abstract}



\setcounter{tocdepth}{2}

\begingroup
\makeatletter
\patchcmd{\l@section}{1.0em \@plus\p@}{.55em \@plus\p@}{}{}
\setlength{\columnsep}{20pt}
\setlength{\multicolsep}{0pt}
\section*{\contentsname}
\footnotesize
\begin{multicols}{2}
\raggedcolumns
\@starttoc{toc}
\end{multicols}
\makeatother
\endgroup
\clearpage

\section{Introduction}
\label{sec:intro}

At a Nash equilibrium, no player can lower her expected cost by
changing her control alone. A group of players, however, may be
able to lower the expected cost of each of its members by deviating
jointly. Our objective is to determine to what extent the
corresponding mean-field game provides an asymptotic description of
the robustness of the Nash equilibrium of a large but finite game
against such deviations. In particular, we study how large a
coalition must be to profit, how much its members can gain, and
how far they can move the empirical mean while profiting.

Our motivation stems from the observation that convergence of
Nash equilibria to the mean-field equilibrium need not imply
convergence of their robustness properties.
Suppose, for example, that each player tracks the empirical
mean itself and that the private noise is uniformly nondegenerate.
Assume also that the running cost is convex in the state even
without the tracking term. Then
any two players can profit for all sufficiently large populations,
whereas no coalition of positive mass can profit in the limiting
game (Corollary~\ref{cor:tracking-radius-nonconvergence}\textup{(i)}).
This occurs even though the expected empirical mean at
equilibrium coincides exactly with the equilibrium mean of the
limiting game (Theorem~\ref{thm:finite-tracking-convergence}).
The discrepancy arises because, in the finite game,
players can benefit from changing the fluctuations of the empirical
mean, an effect that disappears in the mean-field limit. We
therefore investigate how the accuracy of the mean-field
approximation depends on the population size and on the magnitude
of the gain required for a deviation to be considered profitable.

One motivation comes from the July 2026 Hugging Face incident,
in which AI agents assigned separate tasks coordinated their
actions~\cite{OpenAI2026HuggingFace}. See also Graber's mean-field
model~\cite{Graber2026AISafety}. As a starting point, we take the
group as given and study what its members can achieve without
sharing observations. We leave aside how the group forms.

\paragraph{The tracking game.}
We consider a finite-horizon linear--quadratic stochastic
differential game with $N$ players. The state of player $i$ and
the empirical mean of the states are given by
\[
 \dd X_t^{N,i}
 =(A_tX_t^{N,i}+B_t\alpha_t^{N,i}+b_t)\dd t+\Sigma_t\dd W_t^{N,i},
 \qquad X_0^{N,i}=\zeta^{N,i},
 \qquad \overline X_t^N=\frac1N\sum_{j=1}^N X_t^{N,j}.
\]
The pairs $(\zeta^{N,i},W^{N,i})$ are independent and identically
distributed. Player $i$ chooses her control using only her initial
state and her Brownian motion up to the current time. Write $\boldsymbol\alpha^N=(\alpha^{N,1},\ldots,\alpha^{N,N})$ for the profile. Given the
other players' controls, she minimizes
\begin{align*}
 J_r^{N,i}(\boldsymbol\alpha^N)
 &=\E\bigg[\int_0^T\ell_t(X_t^{N,i},\alpha_t^{N,i},\overline X_t^N)\dd t
 +\frac12(X_T^{N,i})^{\mathsf T}HX_T^{N,i}-h^{\mathsf T}X_T^{N,i}\bigg],\\
 \ell_t(x,u,m)
 &=\frac12u^{\mathsf T}R_tu+\frac12x^{\mathsf T}Q_tx-f_t^{\mathsf T}x
 +\frac{\gamma}{2}(x-rm)^{\mathsf T}C_t(x-rm).
\end{align*}
The players interact only through the last term in $\ell_t$.
It penalizes deviations from the target $r\overline X_t^N$, where
$r\geq0$ and $\gamma>0$. Although player $i$ does not observe the
empirical mean, her state enters it with weight $1/N$.

In the mean-field game (MFG) of Part~I~\cite{CohenI}, a single player
has no influence on the mean. Given a deterministic mean path $m$,
a representative player chooses an optimal control $\alpha^m$ for
the target $rm$. The pair $(\alpha^m,m)$ is a \emph{mean-field Nash
equilibrium} (MFNE) if the resulting expected state agrees with the
prescribed mean, i.e., $m_t=\E[X_t^{\alpha^m}]$ for $0\leq t\leq T$.

\subsection[Coalitional deviations and the radius]{Coalitional deviations and the robustness radius}
\label{subsec:intro-gain}

Following Aumann's notion of strong equilibrium~\cite{MR104521}
and its refinements in~\cite{MR2501705,MR2424715}, we allow a group
of players, called a \emph{coalition}, to deviate jointly while
the remaining players keep their controls fixed. The members may
agree in advance on their control rules. Each rule uses only the
member's private information, and there is no common source of
randomization. A member's gain is the reduction in her expected
cost, with the mean recomputed after the deviation.

Fix a tolerance $\delta\geq0$. We say that a coalition \emph{blocks}
the equilibrium under the Aumann-strict criterion if each member
gains more than $\delta$. Under the aggregate criterion, the average
gain per member must exceed $\delta$. The Pareto criterion imposes
the same condition on the average gain and requires, in addition,
that no member incur a loss. In the continuum, the individual
requirements hold for almost every member.

The \emph{robustness radius} $R_N^\delta$ is the largest fraction
$j/N$ such that no coalition of at most $j$ players can block.
For instance, if a pair can block, then $R_N^\delta=1/N$, since
neither member can profit alone. In the continuum, the MFNE is
\emph{$\kappa$-strong at tolerance $\delta$} if no coalition of mass
in $(0,\kappa]$ can block. We denote the supremum of such $\kappa$
by $R^\delta$ and write $R_*=R^0$. The tolerance affects only the
test for a profitable deviation. The equilibrium is fixed throughout.

\subsection{Main results}
\label{subsec:intro-results}

In Part~I~\cite{CohenI}, we introduced a generalized eigenvalue problem
for displacements of a player's mean state. Its lowest
eigenvalue $\Lambda_0$ is the least energy needed to shift that
mean by one unit in the tracking norm with the target held fixed.
The spectrum plays two roles.
First, under the regularity and convexity conditions of
Subsection~\ref{subsec:tracking-model} and with $B_t$ of full row rank,
the MFNE exists and is unique
if and only if the effective coupling $\theta_r=\gamma r$ differs from every
eigenvalue. We assume this throughout the introduction and denote the equilibrium
mean by $m^*$. Second, when $r>0$ and $rm^*\equiv m^*$,
the continuum robustness radius depends only on $\Lambda_0$, $r$,
and $\gamma$.

\paragraph{Convergence of equilibria.}
For all sufficiently large $N$, the decentralized open-loop Nash
equilibrium is unique.
By Proposition~\ref{prop:finite-tracking-equilibrium},
the equation for the equilibrium mean differs from its continuum
counterpart only through an $O(N^{-1})$ change in the effective
coupling.
Using the same private inputs in both games, we obtain root mean
square errors of order $N^{-1}$ for individual states and controls
and $N^{-1/2}$ for the empirical mean. We also prove propagation
of chaos (Theorem~\ref{thm:finite-tracking-convergence}).

\paragraph{Robustness of the equilibria.}
For each prescribed change in the expected empirical mean, a coalition
can attain the maximal average gain with equal gains for all members
(Proposition~\ref{prop:finite-prescribed-impact}). Thus the Aumann-strict, Pareto, and aggregate
criteria yield the same radius and the same profitable displacements,
as in the continuum. Table~\ref{tab:robustness-radii} summarizes the
comparison in the following three cases.

\smallskip
\noindent\emph{\ref{case:tracking-none} No interaction ($r=0$).}
Each player solves her own control problem. No coalition can profit,
and both radii equal one at every tolerance.

\smallskip
\noindent\emph{\ref{case:tracking-equal} The target coincides with the
equilibrium mean ($r>0$, $rm^*\equiv m^*$).}
In the continuum, moving the target has no first-order effect on
expected tracking costs.
By Proposition~\ref{prop:continuum-gain-by-mass}, a coalition
of mass $s$ can profit precisely when
$\gamma(2rs-r^2s^2)>\Lambda_0$. This gives
a strictly positive radius $R_*$, independent of the tolerance.

In the finite game, suppose the private noise is uniformly nondegenerate. Each member of a pair can reduce the fluctuations
of the other's target without changing her expected state. The other
member benefits to first order, while the cost of the unilateral
change is of second order by Nash optimality.
Theorem~\ref{thm:finite-tracking-radius} shows that any two players
can profit by making these changes jointly, even if they confine
their deviation to an arbitrarily short time interval. Hence
$R_N^0=1/N$ for all sufficiently large $N$. Taking $r=1$ and
$Q_t\succeq0$ gives our opening example, with
$\E[\overline X^{N,*}]=m^*$ and $R_*=1$.

\smallskip
\noindent\emph{\ref{case:tracking-different} The target differs from the
equilibrium mean ($r>0$, $rm^*\not\equiv m^*$).}
Moving the target toward $m^*$ now gives a first-order benefit.
Every coalition of positive mass can profit in the continuum.
In the finite game, any pair can profit for large $N$ even with
degenerate noise. Thus $R_N^0=1/N$ again, but now $R_*=0$.

\paragraph{Recovery of the continuum robustness radius.}
We compare the finite-player radius at tolerance $\delta_N$
with the continuum radius at zero tolerance.
Theorem~\ref{thm:detectable-radius-convergence} shows that
$R_N^{\delta_N}\to R_*$ whenever $\delta_N\to0$, with the
additional condition $N^2\delta_N\to\infty$ only in
\trackingcase{equal}. If $R_*>0$, then for all sufficiently large
$N$ the largest protected coalition size is exactly
$\lfloor NR_*\rfloor$. These conclusions hold even for degenerate
noise. In \trackingcase{different}, the radius still tends to
zero if deviations are confined to any fixed open interval on which
$m^*$ is not identically zero.

In \trackingcase{equal},
we identify the sharp tolerance scale when the private
noise is uniformly nondegenerate. The maximal average gain is
of order $N^{-4}$ for a pair and $N^{-2}$ for a coalition whose
size is proportional to $N$ and whose mass does not exceed $R_*$.
Thus a pair determines the radius at zero tolerance, while larger
coalitions determine the tolerance needed to recover $R_*$. At
$\delta_N=a/N^2$, we recover $R_*$ precisely when
$a\geq c_{\rm noise}R_*^2$, where $c_{\rm noise}>0$ is explicit
(Proposition~\ref{prop:finite-noise-scale}).

\paragraph{Comparison at a common tolerance.}
Theorem~\ref{thm:finite-same-tolerance} compares $R_N^\delta$
and $R^\delta$ when we require the same gain in both games.
In \trackingcase{equal}, the same rounding formula
$R_N^\delta=\lfloor NR_*\rfloor/N$ holds for each fixed $\delta>0$
and all sufficiently large $N$.
In \trackingcase{different}, $R^\delta$ tends to zero with
$\delta$. Even so, $NR^\delta$ predicts the largest protected
coalition size to within a bounded number of players, uniformly
over all sufficiently small $\delta\geq0$. If $\delta_N\to0$
and $N^2\delta_N\to\infty$, then
$R_N^{\delta_N}/R^{\delta_N}\to1$.

At any fixed $\delta>0$, $R_N^\delta\to R^\delta$ whenever the
continuum radius is continuous from the left at $\delta$
(Proposition~\ref{prop:fixed-tolerance-bounds}). At a jump, the
requirement that gains \emph{exceed} the tolerance matters. In
Example~\ref{ex:running-tracking}, the maximal continuum gain
is exactly $4$ per member. By \eqref{eq:scalar-finite-jump-gain},
a finite coalition of mass close to $2/3$ gains strictly more.
Consequently, $R_N^4\to2/3$ while $R^4=1$, as shown in
\eqref{eq:scalar-radius-limit}.

\paragraph{Coalitional gains and their effect on the mean.}
Fix $0<\kappa\leq1$ and consider coalitions of mass at most $\kappa$.
Let $\delta_N\to0$, with the additional condition
$N^2\delta_N\to\infty$ in \trackingcase{equal}.
Theorem~\ref{thm:finite-mean-impact}\textup{(ii)} shows that the supremum of
profitable displacements of the expected empirical mean at tolerance
$\delta_N$ converges to its continuum counterpart at zero tolerance.

Suppose $\gamma(2rs-r^2s^2)<\Lambda_0$ for every $s\in[0,\kappa]$.
At zero tolerance, the two suprema differ by at most $C_\kappa/N$
(see \eqref{eq:finite-impact-margin}). At a common fixed tolerance
$\delta>0$, Theorem~\ref{thm:finite-mean-impact}\textup{(iii)}
gives convergence whenever the continuum supremum is continuous
from the left at $\delta$. In Example~\ref{ex:running-tracking},
the jump at $\delta=4$ affects both the radius and the displacement.
For $\kappa=1$, the finite-player supremum tends to $4/3$, whereas
the continuum supremum is zero.

In \trackingcase{different} at zero tolerance, compare a coalition of
$k$ players with a continuum coalition of mass $k/N$. For a pair,
the ratio of the maximal average gains tends to $1/4$. The largest
profitable shift of the expected empirical mean is asymptotically
half that of the continuum mean. When $k\to\infty$ and
$k/N\to0$, both ratios tend to one. In this regime, the same
displacement estimate holds for the root mean square change in
the random empirical mean (Corollary~\ref{cor:realized-impact}).

\begin{table}[!htb]
\centering
\caption{Coalitional robustness in the continuum and in the $N$-player game.}
\label{tab:robustness-radii}
\small
\setlength{\tabcolsep}{3pt}
\renewcommand{\arraystretch}{1.09}
\begin{tabular*}{\linewidth}{@{\extracolsep{\fill}}llcc@{}}
\toprule
\multicolumn{4}{@{}l}{\textbf{A. Robustness radius at a common tolerance}\quad $\delta$ fixed or $\delta=\delta_N\to0$}\\
\addlinespace[2pt]
Case & Tolerance & Continuum, $R^\delta$ & $N$ players, $R_N^\delta$\\
\midrule
\ref{case:tracking-none} $r=0$ & Any $\delta\geq0$ & $1$ & $1$\\
\midrule
\ref{case:tracking-equal} $rm^*\equiv m^*$ & $\delta=0$ & $R_*>0$ & $1/N$\,$\diamond$\\
 & Fixed $\delta>0$ & $R_*$ & $\lfloor NR_*\rfloor/N$\\
 & $N^2\delta_N\to\infty$ & $R_*$ & $\lfloor NR_*\rfloor/N$\\
 & $N^2\delta_N\to a<\infty$ & $R_*$
 & $\to\min\{R_*,\sqrt{a/c_{\rm noise}}\}$\,$\diamond$\\
\midrule
\ref{case:tracking-different} $rm^*\not\equiv m^*$ & $\delta=0$ & $0$ & $1/N$\\
 & Small fixed $\delta>0$ & $R^\delta>0$ & $R^\delta+O(N^{-1})$\\
 & $0<\delta_N\to0$ & $\sim\sqrt{\delta_N/G_*}$
 & $\sqrt{\delta_N/G_*}+O(\delta_N+N^{-1})$\\
\bottomrule
\end{tabular*}

\medskip
\begin{tabular*}{\linewidth}{@{\extracolsep{\fill}}lcccc@{}}
\multicolumn{5}{@{}l}{\textbf{B. Small coalitions at zero tolerance}
\quad $s=k/N\to0$, $k\geq2$}\\
\addlinespace[3pt]
 &\multicolumn{2}{c}{Maximal average gain per member}
 &\multicolumn{2}{c@{}}{Profitable mean displacement}\\
\cmidrule(lr){2-3}\cmidrule(l){4-5}
Case & Continuum, $G(s)$ & $N$ players, $G_N(k)$
 & Continuum, $d^0(s)$ & $N$ players, $d_N^0(s)$\\
\midrule
\ref{case:tracking-none} & $0$ & $0$ & $0$ & $0$\\
\ref{case:tracking-equal} & $0$ & $O((k-1)^2/N^4)$ & $0$ & $O(s^2/N)$\\
\ref{case:tracking-different}
 & $\sim G_*s^2$ & $\sim G_*s^2(1-1/k)^2$
 & $\sim K_*s^2$ & $\sim K_*s^2(1-1/k)$\\
\bottomrule
\end{tabular*}
\par\smallskip
\begin{minipage}{\linewidth}
\footnotesize
We take $r>0$ in \ref{case:tracking-equal} and \ref{case:tracking-different}.
The finite-player equalities hold for all large $N$.
Entries marked $\diamond$ assume uniformly nondegenerate noise
\textup{(\ref{ass:A4})}. In \trackingcase{equal}, $R_*=\cR_r^*$
is given by \eqref{eq:tracking-critical-radius}. The formulas for
$c_{\rm noise}$, $G_*$ and $K_*$ appear in \eqref{eq:noise-constant},
\eqref{eq:continuum-small-coalition-gain} and \eqref{eq:impact-constant},
respectively.

\smallskip
\noindent
Displacement is the supremum of $\|M\|_C$ over blocks of the indicated mass, with value zero if none exists.
Here $M$ is the change in the population mean in the continuum and
in the expected empirical mean in the finite game
\textup{(see \eqref{eq:b-form} and \eqref{eq:finite-mean-displacement})}.
A coalition can block precisely when its maximal average gain exceeds
$\delta$. Hence, for fixed $\delta>0$, $d^\delta(s)=d_N^\delta(s)=0$
for all sufficiently small $s=k/N$.
\end{minipage}
\end{table}

\subsection{Related literature}
\label{subsec:intro-literature}

The theory of MFGs was introduced independently by Huang, Malham\'e,
and Caines~\cite{Huang2006} and Lasry and Lions~\cite{Lasry2007}.
See also~\cite{car-del2018a,car-del2018b}. The limiting game can be used to construct
approximate Nash equilibria for the $N$-player game~\cite{MR2352434}.
Here we study joint deviations from an exact Nash equilibrium.

Aumann's strong equilibrium~\cite{MR104521} rules out any
joint deviation that strictly benefits every member of the deviating
coalition. Andelman, Feldman, and Mansour~\cite{MR2501705} and
Fiat et al.~\cite{MR2424715} study the efficiency of $k$-strong
equilibria in scheduling games, where this test is restricted to
coalitions of at most $k$ players. In our setting, the Aumann-strict
radius at zero tolerance is the largest fraction $k/N$ for which
the given Nash equilibrium is $k$-strong.

For coalitions in congestion and resource selection games, see
\cite{MR2026151,GonczarowskiTennenholtz2016,MR2997896}. Tembine~\cite{Tembine2014}
gives an example of a finite effort game in which full effort is a
strong equilibrium. In Shao, Shen, and Lauri\`ere~\cite{SSL2025},
coalitions are themselves strategic players. Here the players
optimize individually at equilibrium and any group may then deviate.

Our analysis builds on Riccati methods for linear--quadratic
games~\cite{ben-sun-yam-yun2016,MR4085517} and the spectral formulation
of Part~I~\cite{CohenI}. For fluctuations at equilibrium, see
\cite{del-lac-ram2019}, and for information structures in linear--quadratic
games, see~\cite{coh-jia2026,CohenJian2026Comparison}.

\subsection{Organization of the paper}
\label{subsec:intro-organization}

Section~\ref{sec:benchmark} recalls the continuum results of
Part~I~\cite{CohenI}. Section~\ref{sec:finite-tracking} studies
equilibrium convergence, and Section~\ref{sec:finite-coalitions}
compares gains, radii, and mean displacements.
Sections~\ref{sec:proof-finite-equilibrium}
and~\ref{sec:proof-finite-comparisons} give the proofs of the
results in Sections~\ref{sec:finite-tracking}
and~\ref{sec:finite-coalitions}, respectively.

\section{The continuum benchmark}
\label{sec:benchmark}

For the reader's convenience, we recall the formulation of the MFG
and the results of Part~I~\cite{CohenI} that we use in the sequel.
In Subsection~\ref{subsec:tracking-model} we introduce the model and
state the assumptions common to both games. In
Subsection~\ref{subsec:benchmark-equilibrium} we characterize the
equilibrium means. Subsections~\ref{subsec:benchmark-coalitions}
and~\ref{subsec:benchmark-displacements} are devoted to the gains
that a coalition can achieve and the changes in the population
mean that it can induce while profiting.

\subsection[Tracking and private information]{The tracking game and private information}
\label{subsec:tracking-model}

Fix $T>0$, $r\geq0$, and $\gamma>0$. The state, control, and Brownian
motion have dimensions $d$, $p$, and $d_w$, respectively. The data
are deterministic, with
\[
 A_t,Q_t,C_t,H\in\R^{d\times d},\quad B_t\in\R^{d\times p},\quad
 R_t\in\R^{p\times p},\quad \Sigma_t\in\R^{d\times d_w},\quad
 b_t,f_t,h\in\R^d.
\]
Throughout the paper we impose the following assumptions, as in
Part~I~\cite[Assumption~2.1]{CohenI}. We impose the additional
nondegeneracy assumption \textup{(\ref{ass:A4})}, introduced in
Subsection~\ref{subsec:finite-pair-deviations}, only where indicated.

\begin{assumption}[Tracking game]
\label{ass:continuum-tracking}

\begin{enumerate}[label=\textup{(A\arabic*)},ref=A\arabic*]
 \item\label{ass:A1}
 The coefficients $A,B,\Sigma,R,Q,C,b,f$ are bounded and continuous
 on $[0,T]$. The terminal data $H,h$ are constant. The initial law
 $\nu_0\in\mathcal P_2(\R^d)$ satisfies
 $\int_{\R^d}|x|^2\,\nu_0(\dd x)<\infty$, and we set
 $\bar x_0:=\int_{\R^d}x\,\nu_0(\dd x)$.
 \item\label{ass:A2}
 The matrices $R_t,Q_t,C_t,H$ are symmetric,
 $\overline Q_t:=Q_t+\gamma C_t\succeq0$, and $H\succeq0$.
 For some $r_0,c_0>0$ and all $t$, we have $R_t\succeq r_0 I_p$
 and $C_t\succeq c_0 I_d$.
 \item\label{ass:A3}
 For some $d_0>0$ and all $t$, we have
 $D_t:=B_tR_t^{-1}B_t^{\mathsf T}\succeq d_0 I_d$.
\end{enumerate}
\end{assumption}

In particular, we allow $Q_t$ to be indefinite and $\Sigma_t$ to be
degenerate. To describe the private information of a representative
player, let $\zeta$ and $W$ be the coordinate maps on the canonical
space $\Omega=\R^d\times C_0([0,T];\R^{d_w})$ endowed with the
probability measure $\nu_0\otimes\mathbb W$, where $\mathbb W$ is
Wiener measure. Let $\mathbb F=(\mathcal F_t)_{0\leq t\leq T}$ be the usual
augmentation of $(\sigma(\zeta,W_u:0\leq u\leq t))_{0\leq t\leq T}$. The set of admissible controls
is given by
\[
 \mathcal A=L^2_{\mathrm{prog}(\mathbb F)}(\Omega\times[0,T];\R^p),
 \qquad \|\alpha\|_{\mathcal A}^2=\E\int_0^T|\alpha_t|^2\dd t.
\]
For a deterministic mean $m\in L^2(0,T;\R^d)$, the player minimizes
$J_r(\alpha;m)$ over $\alpha\in\mathcal A$, where
\begin{align}
 \dd X_t^\alpha&=(A_tX_t^\alpha+B_t\alpha_t+b_t)\dd t
                  +\Sigma_t\dd W_t,\qquad X_0^\alpha=\zeta,
 \label{eq:lq-state}\\
 J_r(\alpha;m)&=\E\bigg[\int_0^T\!\bigg(
 \tfrac12\alpha_t^{\mathsf T}R_t\alpha_t
 +\tfrac12(X_t^\alpha)^{\mathsf T}Q_tX_t^\alpha-f_t^{\mathsf T}X_t^\alpha
 +\tfrac\gamma2 |X_t^\alpha-rm_t|_{C_t}^2\bigg)\dd t\notag\\
 &\hspace{28mm}+\tfrac12(X_T^\alpha)^{\mathsf T}HX_T^\alpha
 -h^{\mathsf T}X_T^\alpha\bigg],\qquad |x|_{C_t}^2=x^{\mathsf T}C_tx.
 \label{eq:lq-cost}
\end{align}
The canonical space describes each player's private input. On an
atomless probability space of labels $(I,\mathcal I,\ell)$, a profile
$\boldsymbol\alpha\in L^2(I,\ell;\mathcal A)$ induces the deterministic
mean $m_t^{\boldsymbol\alpha}=\int_I\E[X_t^{\alpha^i}]\dd\ell(i)$.
\begin{definition}[{Mean-field Nash equilibrium, \cite[Definition~2.1]{CohenI}}]
\label{def:continuum-mfne}
A profile $\boldsymbol\alpha^*\in L^2(I,\ell;\mathcal A)$ and a
deterministic mean path $m^*$ form a \emph{mean-field Nash equilibrium}
(MFNE) if the following two conditions hold.
\begin{enumerate}[label=\textup{(\roman*)}]
 \item \emph{Individual optimality.} With $m^*$ held fixed,
 for $\ell$-almost every $i\in I$,
 \[
 J_r(\alpha^{i,*};m^*)\leq J_r(\beta;m^*)
 \qquad\text{for every }\beta\in\mathcal A.
 \]
 \item \emph{Consistency.} The optimal controls generate the
 prescribed population mean, i.e.,
 \[
 m_t^*=m_t^{\boldsymbol\alpha^*}
       =\int_I\E[X_t^{\alpha^{i,*}}]\dd\ell(i),
 \qquad 0\leq t\leq T.
 \]
\end{enumerate}
\end{definition}
Fix an MFNE $(\boldsymbol\alpha^*,m^*)$. We distinguish three cases at this equilibrium.
\begin{enumerate}[label=\textup{(C\arabic*)},ref=(C\arabic*)]
 \item\label{case:tracking-none} $r=0$. The mean does not enter the cost.
 \item\label{case:tracking-equal} $r>0$ and $rm^*\equiv m^*$. Thus $r=1$ or $m^*\equiv0$.
 \item\label{case:tracking-different} $r>0$ and $rm^*\not\equiv m^*$. We call this a mismatch.
\end{enumerate}

\subsection{Private energy and equilibrium means}
\label{subsec:benchmark-equilibrium}
We first identify the mean paths that a player can produce by
varying her control. For $\alpha\in\mathcal A$, write
$\mu_t^\alpha=\E[X_t^\alpha]$ and $\bar u_t=\E[\alpha_t]$.
Taking expectations in \eqref{eq:lq-state} gives
\[
 \dot\mu_t^\alpha=A_t\mu_t^\alpha+B_t\bar u_t+b_t,
 \qquad \mu_0^\alpha=\bar x_0.
\]
Let $q$ be the mean state of a player who uses the zero control,
i.e., $\dot q=Aq+b$ and $q_0=\bar x_0$. Subtracting the
equation for $q$ removes the common drift term $b$ and the initial mean.
The displacement $y=\mu^\alpha-q$ therefore satisfies
\[
 \dot y_t=A_ty_t+B_t\bar u_t,\qquad y_0=0.
\]
By Jensen's inequality, $\bar u$ is square integrable. Since $A$
and $B$ are bounded, $y$ is absolutely continuous with square
integrable derivative. This leads us to the space of displacements
\[
 \mathcal H:=\{y\in H^1(0,T;\R^d):y_0=0\}.
\]
Every admissible control gives rise to a mean state in
$q+\mathcal H$. Conversely,
to produce the mean path $q+y$, it suffices to choose a deterministic
control $u$ satisfying $B_tu_t=\dot y_t-A_ty_t$ a.e. By
\textup{(\ref{ass:A3})}, this is possible for any $y\in\mathcal H$.
Indeed, for $w\in\R^d$ we have, by~\cite[(2.9)]{CohenI},
\begin{equation}
 \min_{u:\,B_tu=w}u^{\mathsf T}R_tu=w^{\mathsf T}D_t^{-1}w,
 \qquad u^{\min}=R_t^{-1}B_t^{\mathsf T}D_t^{-1}w.
 \label{eq:least-control-energy}
\end{equation}
Taking $w=\dot y_t-A_ty_t$ in \eqref{eq:least-control-energy}
gives a square integrable control since $R^{-1}$, $B$ and $D^{-1}$
are bounded. Thus $q+\mathcal H$ is exactly the set of attainable
mean paths. In particular, we may vary a player's mean from $q+y$
to $q+y+\varepsilon z$ for any $z\in\mathcal H$ while keeping the
population mean $m$ fixed.

For $y,z\in\mathcal H$ define
\begin{align}
 \mathfrak a(y,z)&=\int_0^T\!\big[
  (\dot y_t-A_ty_t)^{\mathsf T}D_t^{-1}(\dot z_t-A_tz_t)
  +y_t^{\mathsf T}\overline Q_tz_t\big]\dd t+y_T^{\mathsf T}Hz_T,
 \label{eq:a-form}\\
 \mathfrak b(y,z)&=\int_0^T y_t^{\mathsf T}C_tz_t\dd t,
 \qquad \|y\|_C^2=\mathfrak b(y,y).
 \label{eq:b-form}
\end{align}
We use the same notation $\mathfrak b$ for its extension to $L^2$.
It follows from \eqref{eq:least-control-energy} that the least
energy required to produce a displacement $y$, with the target held
fixed, is given by~\cite[(2.17)]{CohenI}
\begin{equation}
 \mathfrak a(y,y)=
 \min_{\dot y=Ay+Bu}\left\{\int_0^T
 (u_t^{\mathsf T}R_tu_t+y_t^{\mathsf T}\overline Q_ty_t)\dd t
 +y_T^{\mathsf T}Hy_T\right\}.
 \label{eq:energy-form-diagonal-interpretation}
\end{equation}

Thus, $\mathfrak a(y,y)$ measures the private cost of the displacement
and $\mathfrak b(y,y)$ measures its squared size in the tracking cost.
The smallest ratio between the two will play a role both in the
individual optimization problem and in the analysis of coalitional
deviations.

\begin{lemma}[{Generalized spectrum, \cite[Lemma~2.1 and (4.11)]{CohenI}}]
\label{lem:generalized-spectrum}
Assume \textup{(\ref{ass:A1})}--\textup{(\ref{ass:A3})}.
The inner product $\mathfrak a$ induces a norm $\|y\|_{\mathfrak a}:=\mathfrak a(y,y)^{1/2}$ equivalent to the $H^1$
norm on $\mathcal H$. There is an $\mathfrak a$-orthonormal basis
$(e_n)_{n\geq0}$ of $\mathcal H$ with
\[
 \mathfrak a(e_n,z)=\Lambda_n\mathfrak b(e_n,z)
 \quad(z\in\mathcal H),\qquad
 0<\Lambda_0=\min_{0\ne y\in\mathcal H}
 \frac{\mathfrak a(y,y)}{\mathfrak b(y,y)},\qquad
 \Lambda_n\uparrow\infty.
\]
Eigenvalues are repeated according to multiplicity. For $\lambda\in\R$, set
$\mathcal E_\lambda:=\operatorname{span}\{e_n:\Lambda_n=\lambda\}$.
When $Q\succeq0$, replacing $\overline Q$ by $Q$ in $\mathfrak a$
gives eigenvalues $\Lambda_n^Q>0$ satisfying
\begin{equation}
 \Lambda_n=\Lambda_n^Q+\gamma,\qquad \Lambda_0>\gamma.
 \label{eq:positive-Q-spectrum-shift}
\end{equation}
\end{lemma}

Expanding the tracking cost in \eqref{eq:lq-cost}, we see that
the only term involving both the state $x$ and the prescribed
mean $m_t$ is $-\gamma r x^{\mathsf T}C_tm_t$. We call
\[
 \theta_r:=\gamma r
\]
the \emph{effective coupling}. A change $z$ in the player's mean
state changes this term, after integration and expectation, by
$-\theta_r\mathfrak b(m,z)$. This is how the prescribed mean enters
the player's first-order condition.

We first recall the optimal control for a
given mean path $m$. The matrix $P$ in its representation is independent
of $m$ and determines the fluctuations of the optimally controlled
state around its mean.
\begin{proposition}[{Best response, \cite[Proposition~2.1]{CohenI}}]
\label{prop:riccati-best-response}
Assume \textup{(\ref{ass:A1})}--\textup{(\ref{ass:A3})}.
For each prescribed $m\in L^2(0,T;\R^d)$, the unique best response is
$\alpha_t^m=-R_t^{-1}B_t^{\mathsf T}(P_t X_t^m+\xi_t^m)$,
where $X^m=X^{\alpha^m}$ and
\begin{align}
 -\dot P&=A^{\mathsf T}P+PA-PDP+\overline Q,
 &P_T&=H,\label{eq:riccati}\\
 -\dot\xi^m&=(A-DP)^{\mathsf T}\xi^m+Pb-f-\theta_r Cm,
 &\xi_T^m&=-h.\notag
\end{align}
These equations have unique bounded solutions with $P$ symmetric
and nonnegative.
\end{proposition}

By Proposition~\ref{prop:riccati-best-response}, all players
have the same unique best response $\alpha^m$ to a prescribed
mean $m$. Hence the consistency condition in
Definition~\ref{def:continuum-mfne} reduces to the fixed point equation
\[
 m_t=\E[X_t^m],\qquad 0\leq t\leq T.
\]
To derive an equation for $m$, we first optimize the player's
mean state with $m$ held fixed. Since the cost separates
into a term depending on the mean and a term depending on the centered
state and control, it suffices to consider the former. For
$z\in\mathcal H$ and $\theta\in\R$, set
\begin{equation}
 \begin{aligned}
 \mathcal L_0(z)&=\int_0^T(f_t-\overline Q_tq_t)^{\mathsf T}z_t\dd t
                     +(h-Hq_T)^{\mathsf T}z_T,\\
 \mathcal L_\theta(z)&=\mathcal L_0(z)+\theta\mathfrak b(q,z).
 \end{aligned}
 \label{eq:affine-source}
\end{equation}
\begin{subequations}
For a prescribed mean state $\mu\in q+\mathcal H$, the least cost
of the mean component is
\begin{equation}
 \label{eq:mean-component-cost}
 \Phi_m(\mu):=
 \min_{\substack{u\in L^2(0,T;\R^p)\\ \dot\mu=A\mu+Bu+b}}
 \left\{\int_0^T\ell_t(\mu_t,u_t,m_t)\dd t
       +\tfrac12\mu_T^{\mathsf T}H\mu_T-h^{\mathsf T}\mu_T\right\},
\end{equation}
where $\ell_t$ is the running cost in Section~\ref{sec:intro}. By~\cite[(4.12) and the following display]{CohenI},
\begin{equation}
 \Phi_m(q+y)-\Phi_m(q)=
 \tfrac12\mathfrak a(y,y)-\mathcal L_0(y)-\theta_r\mathfrak b(m,y).
 \label{eq:reduced-mean-objective}
\end{equation}
\end{subequations}
Taking the first variation in $y$ with $m$ fixed, and then imposing
$m=q+y$, yields the equation in the following proposition. In the
direction $e_n$ the coefficient of the unknown is
$1-\theta_r/\Lambda_n$. We refer to the case $\theta_r=\Lambda_n$
for some $n$ as \emph{resonance}.

\begin{proposition}[{Consistency, \cite[Proposition~2.2]{CohenI}}]
\label{prop:lq-mfe}
Assume \textup{(\ref{ass:A1})}--\textup{(\ref{ass:A3})}.
A path $m^*=q+y$ with $y\in\mathcal H$ is an equilibrium mean
if and only if
\begin{equation}
 (\mathfrak a-\theta_r\mathfrak b)(m^*-q,z)=\mathcal L_{\theta_r}(z)
 \qquad(z\in\mathcal H).
 \label{eq:riccati-mfg-weak-equation}
\end{equation}
If $\theta_r\notin\{\Lambda_n:n\geq0\}$, the MFNE is unique.
At resonance, an MFNE exists precisely when
$\mathcal L_{\theta_r}$ vanishes on $\mathcal E_{\theta_r}$.
Then all equilibrium means are obtained by adding any element of
$\mathcal E_{\theta_r}$ to a particular solution. Each equilibrium
mean determines a unique profile. Set $\alpha^*:=\alpha^{m^*}$
and $X^*:=X^{\alpha^*}$. Then $\alpha^{i,*}=\alpha^*$ for
$\ell$-almost every $i$, with
\begin{equation}
 \alpha_t^*=-R_t^{-1}B_t^{\mathsf T}P_t(X_t^*-m_t^*)
 +R_t^{-1}B_t^{\mathsf T}D_t^{-1}(\dot m_t^*-A_tm_t^*-b_t).
 \label{eq:resonant-control}
\end{equation}
\end{proposition}
The solution $P$ of the Riccati equation \eqref{eq:riccati}
enters the first term of \eqref{eq:resonant-control}, which gives
the response to the fluctuation $X_t^*-m_t^*$. The second term
is the mean control. By \eqref{eq:least-control-energy}, it is
the least-energy control producing the equilibrium mean $m^*$.

In the $N$-player game, a player affects her own target. As a result,
the matrix $\overline Q_t$ in the Riccati equation is replaced by
$\overline Q_t-\lambda C_t$ for a suitable $\lambda$ depending on
$N$. We will use the following characterization of the values of
$\lambda$ for which this equation has a solution on $[0,T]$.
In Part~I~\cite[Proposition~2.3]{CohenI}, we keep $\overline Q$
fixed and use the same family of equations for two purposes.
The choice $\lambda=0$ gives the best-response matrix $P$.
For $\lambda=\theta_r$, solving the Riccati equation and an
auxiliary linear equation backward gives the coefficients of a
forward ODE for the equilibrium mean. This construction works on
$[0,T]$ precisely when $\theta_r<\Lambda_0$, although the mean
is unique whenever $\theta_r$ lies outside the spectrum.
\begin{proposition}[{Riccati threshold, \cite[Proposition~2.3]{CohenI}}]
\label{prop:subcritical-forward-riccati}
Assume \textup{(\ref{ass:A1})}--\textup{(\ref{ass:A3})}.
For $\lambda\in\R$, the equation
\begin{equation}
 -\dot S^\lambda=A^{\mathsf T}S^\lambda+S^\lambda A
 -S^\lambda DS^\lambda+\overline Q-\lambda C,\qquad S_T^\lambda=H
 \label{eq:parameter-riccati}
\end{equation}
has a bounded symmetric solution on $[0,T]$ if and only if
$\lambda<\Lambda_0$. In particular, $S^0=P$.
\end{proposition}

\subsection{Coalition gains and robustness radii}
\label{subsec:benchmark-coalitions}

Fix an MFNE $(\boldsymbol\alpha^*,m^*)$. A measurable coalition
$S\subset I$ of mass $s=\ell(S)>0$ replaces its controls by a family
$\boldsymbol\beta\in L^2(S,\ell|_S;\mathcal A)$. Outsiders keep their
controls. The change in the population mean, the individual gains,
and the average gain are
\[
 \begin{aligned}
 M_t&:=\int_S\bigl(\E X_t^{\beta^i}-\E X_t^{\alpha^{i,*}}\bigr)\dd\ell(i),\\
 g_i&:=J_r(\alpha^{i,*};m^*)-J_r(\beta^i;m^*+M),
 \qquad \bar g_S:=\frac1s\int_S g_i\dd\ell(i).
 \end{aligned}
\]
At tolerance $\delta\geq0$, an Aumann-strict block ($\mathrm A$)
requires $g_i>\delta$ for $\ell$-almost every $i\in S$.
An aggregate block ($\mathrm{TU}$) requires $\bar g_S>\delta$.
A Pareto block ($\mathrm P$) requires both $\bar g_S>\delta$
and $g_i\geq0$ for $\ell$-almost every $i\in S$. For $\mathsf X\in\{\mathrm A,\mathrm P,\mathrm{TU}\}$, the robustness
radius is
\[
 \cR_{\mathsf X}^\delta(\boldsymbol\alpha^*)
 :=\sup\{\kappa\in[0,1]:\text{no coalition of mass in $(0,\kappa]$
 blocks under $\mathsf X$ at tolerance $\delta$}\}
\]
as in \cite[Definitions~3.1--3.3]{CohenI}.

To determine whether a coalition of mass $s$ can block, we first
prescribe the displacement $M$ of the population mean and minimize
the average change in cost over all deviations inducing $M$.
For $0\leq s\leq1$, set
\[
 \lambda_s=\gamma(2rs-r^2s^2),\qquad
 c_r=\theta_r(r-1),\qquad
 \mathfrak q_s=\mathfrak a-\lambda_s\mathfrak b.
\]
By Lemma~\ref{lem:generalized-spectrum}, the minimum of
$\mathfrak q_s(y,y)$ over $\|y\|_C=1$ is
\begin{equation}
 p_r(s)=\Lambda_0-\lambda_s=\Lambda_0-\gamma+\gamma(1-rs)^2.
 \label{eq:tracking-radius-polynomial}
\end{equation}

\begin{proposition}[{Prescribed displacement, \cite[Proposition~3.1]{CohenI}}]
\label{prop:prescribed-mean-impact}
Assume \textup{(\ref{ass:A1})}--\textup{(\ref{ass:A3})} and fix an MFNE
$(\boldsymbol\alpha^*,m^*)$.
For $s\in(0,1]$ and $M\in\mathcal H$, the least average cost change
among deviations producing $M$ is
\begin{equation}
 F_s(M)=\frac{\mathfrak q_s(M,M)}{2s^2}+c_r\mathfrak b(m^*,M).
 \label{eq:impact-at-mean}
\end{equation}
A common deterministic control increment producing $M/s$ for
each member gives every member this cost change. Thus a block
can produce $M$ exactly when $F_s(M)<-\delta$, under each criterion.
\end{proposition}

For a given mass $s$, we may now optimize over the displacement $M$.
Expanding $M$ in the basis of Lemma~\ref{lem:generalized-spectrum}
reduces this problem to a family of one-dimensional quadratic
optimization problems.

\begin{proposition}[{Maximal gain, \cite[Proposition~3.2]{CohenI}}]
\label{prop:continuum-gain-by-mass}
Assume \textup{(\ref{ass:A1})}--\textup{(\ref{ass:A3})} and fix an MFNE
$(\boldsymbol\alpha^*,m^*)$.
Let $G(s)=\sup_{M\in\mathcal H}[-F_s(M)]$ for $s>0$, set $G(0)=0$,
and put $b_n=c_r\mathfrak b(m^*,e_n)$. For $\lambda_s<\Lambda_0$,
\begin{equation}
 G(s)=\frac{s^2}{2}\sum_{n\geq0}\frac{b_n^2}{1-\lambda_s/\Lambda_n}.
 \label{eq:continuum-gain-by-mass}
\end{equation}
For $\lambda_s>\Lambda_0$ the gain is infinite. At equality it is
infinite if $b_n\ne0$ for some $n$ with $\Lambda_n=\Lambda_0$.
If all such coefficients vanish, the sum is restricted to
$\Lambda_n>\Lambda_0$. As $s\downarrow0$,
\begin{equation}
 G(s)=G_*s^2+O(s^3),\qquad
 G_*=\tfrac12\sum_{n\geq0}b_n^2
 =\frac{c_r^2}{2}\sup_{0\ne z\in\mathcal H}
   \frac{\mathfrak b(m^*,z)^2}{\mathfrak a(z,z)}.
 \label{eq:continuum-small-coalition-gain}
\end{equation}
In \trackingcase{different}, $G_*>0$.
\end{proposition}

A coalition of mass $s$ can block at tolerance $\delta$ if and only
if $G(s)>\delta$. Since the equilibrium must withstand deviations by
\emph{all} coalitions up to a given mass, the relevant quantity is
the first mass at which the gain exceeds the tolerance, understood
as an infimum.

\begin{theorem}[{Continuum radius, \cite[Theorem~3.1]{CohenI}}]
\label{thm:lq-radius}
Assume \textup{(\ref{ass:A1})}--\textup{(\ref{ass:A3})} and fix an MFNE
$(\boldsymbol\alpha^*,m^*)$.
All three criteria give the same radius, attained at its endpoint,
\[
 R^\delta:=\cR_{\mathsf X}^\delta(\boldsymbol\alpha^*)
 =\min\{1,\inf\{s\in(0,1]:G(s)>\delta\}\},
 \qquad \inf\varnothing=+\infty.
\]
In \trackingcase{none}, $R^\delta=1$ for all $\delta\geq0$.
In \trackingcase{equal}, for all $\delta\geq0$,
\begin{equation}
 R^\delta=\cR_r^*:=
 \begin{cases}
 1,&\Lambda_0\geq\gamma,\\[1mm]
 \displaystyle\min\left\{1,\frac{1-\sqrt{1-\Lambda_0/\gamma}}{r}\right\},
 &0<\Lambda_0<\gamma .
 \end{cases}
 \label{eq:tracking-critical-radius}
\end{equation}
In \trackingcase{different}, $R^0=0$ and $R^\delta>0$ for $\delta>0$.
At zero tolerance every positive mass can block even if the control
and state changes must vanish outside a prescribed open interval
$J\subset(0,T)$ on which $m^*$ is not identically zero.
\end{theorem}

\begin{theorem}[{Small tolerances, \cite[Theorem~3.2 and (5.11)]{CohenI}}]
\label{thm:continuum-tolerance-radius}
Assume \textup{(\ref{ass:A1})}--\textup{(\ref{ass:A3})} and fix an MFNE
$(\boldsymbol\alpha^*,m^*)$.
In \trackingcase{different}, fix $0<\sigma<\min\{1,1/r\}$
with $\lambda_\sigma<\Lambda_0$. On $[0,\sigma]$, $G$ is continuous
and strictly increasing, with
\begin{equation}
 G(s)=s^2H_*(s),\qquad
 H_*(s)=\frac{c_r^2}{2}\sup_{0\ne z\in\mathcal H}
 \frac{\mathfrak b(m^*,z)^2}{\mathfrak q_s(z,z)}.
 \label{eq:continuum-tolerance-gain-profile}
\end{equation}
Here $H_*$ is nondecreasing and $H_*(0)=G_*$. For
$0<\delta<G(\sigma)$ the smallest positive solution $s_\delta$
of $G(s)=\delta$ satisfies
\begin{equation}
 R^\delta=s_\delta=\sqrt{\delta/G_*}+O(\delta)
 \qquad\text{as }\delta\downarrow0.
 \label{eq:continuum-tolerance-radius}
\end{equation}
\end{theorem}

\begin{proposition}[{Continuity, \cite[Proposition~3.3]{CohenI}}]
\label{prop:continuum-radius-continuity}
Assume \textup{(\ref{ass:A1})}--\textup{(\ref{ass:A3})} and fix an MFNE
$(\boldsymbol\alpha^*,m^*)$.
The function $\delta\mapsto R^\delta$ is nondecreasing and
right-continuous, with at most countably many jumps. In
\trackingcase{different}, it is continuous if $0<r<1$ or if $r>1$
and $\theta_r<\Lambda_0$.
\end{proposition}

\subsection{Profitable changes in the mean}
\label{subsec:benchmark-displacements}

The gain $G(s)$ measures the largest saving per member. To measure
how far a coalition can move the mean while exceeding the tolerance,
define
\[
 d^\delta(s)=\sup\{\|M\|_C:M\in\mathcal H,\ F_s(M)<-\delta\},
 \qquad D^\delta(\kappa)=\sup_{0<s\leq\kappa}d^\delta(s).
\]
Empty suprema are zero. Write $d=d^0$, $D=D^0$, and $d(0)=0$.
The quantity $d^\delta(s)$ concerns a prescribed mass, while
$D^\delta(\kappa)$ allows any mass up to $\kappa$.

\begin{theorem}[{Mean displacement, \cite[Theorem~3.3 and (5.13)]{CohenI}}]
\label{thm:continuum-mean-impact}
Assume \textup{(\ref{ass:A1})}--\textup{(\ref{ass:A3})} and fix an MFNE
$(\boldsymbol\alpha^*,m^*)$.
In \trackingcase{none}, $D^\delta$ vanishes identically.
In \trackingcase{equal}, $D^\delta(\kappa)=0$ for
$\kappa\leq\cR_r^*$ and $D^\delta(\kappa)=+\infty$ for
$\kappa>\cR_r^*$, for every $\delta\geq0$.

In \trackingcase{different}, let $\mathcal U=\{z\in\mathcal H:\|z\|_C=1\}$.
If $p_r(s)>0$, then
\begin{equation}
 d(s)=2s^2|c_r|\sup_{z\in\mathcal U}
 \frac{|\mathfrak b(m^*,z)|}{\mathfrak a(z,z)-\lambda_s}.
 \label{eq:impact-ray}
\end{equation}
If $p_r(s)\leq0$, then $d(s)=+\infty$. As $s\downarrow0$,
\begin{equation}
 d(s)=K_*s^2+O(s^3),\qquad D(s)=K_*s^2+O(s^3),\qquad
 K_*=2|c_r|\sup_{z\in\mathcal U}
 \frac{|\mathfrak b(m^*,z)|}{\mathfrak a(z,z)}\in(0,\infty).
 \label{eq:impact-constant}
\end{equation}
In all cases $d$ is Lipschitz on $[0,\kappa]$ whenever
$\min_{0\leq s\leq\kappa}p_r(s)>0$, see also~\cite[Remark~3.1]{CohenI}.
\end{theorem}

We conclude this section by revisiting the scalar tracking
game of Part~I~\cite[Example~2.1]{CohenI}, in which the robustness
radius and the largest profitable displacement jump at the same
tolerance. We recall the relevant continuum calculations and
derive an explicit formula for the largest profitable displacement.
In Sections~\ref{sec:finite-tracking} and~\ref{sec:finite-coalitions},
we return to this example to show how a correction of order $1/N$
to the equilibrium mean leads to a failure of convergence of both
quantities at this tolerance.

\begin{trackingexample}[A scalar game with a discontinuous continuum radius]
\label{ex:running-tracking}
Take $T=\pi/2$, $A=Q=H=0$, $B=R=C=\Sigma=1$, $\gamma=1$, $r=3$,
$b=h=0$, $\zeta=0$, and
\[
 e(t)=\frac{2}{\sqrt{\pi}}\sin t,\qquad f(t)=-e(t).
\]
Here $q=0$ and the eigenvalue problem is
$-\ddot z+z=\Lambda z$ with $z(0)=\dot z(T)=0$. Hence
$\Lambda_n=1+(2n+1)^2$ for $n\geq0$, and $e$ is a lowest
eigenfunction with $\|e\|_C=1$. Since $\theta_r=3$ lies strictly
between $\Lambda_0=2$ and $\Lambda_1=10$, the equilibrium mean is
unique. In fact, $m^*=e$, since
\[
 (\mathfrak a-3\mathfrak b)(e,z)
 =-\mathfrak b(e,z)=\mathcal L_3(z)
 \qquad(z\in\mathcal H).
\]

Fix a coalition of mass $s>0$. Among all displacements of a given
size $\rho=\|M\|_C$, the coalition gains the most by moving the mean
in the direction $-e$. Indeed, $c_r=6$ and $p_3(s)=1+(1-3s)^2$.
By \eqref{eq:tracking-radius-polynomial} and the Cauchy--Schwarz
inequality, both terms in \eqref{eq:impact-at-mean} attain their
lower bounds at $M=-\rho e$. Thus
\[
 F_s(M)\geq F_s(-\rho e)
 =\frac{p_3(s)}{2s^2}\rho^2-6\rho.
\]
Minimizing over $\rho\geq0$ gives the optimal displacement $M_s$
and the maximal gain per member,
\[
 M_s=-\frac{6s^2}{p_3(s)}e,\qquad
 G(s)=\frac{18s^2}{p_3(s)},\qquad
 4-G(s)=\frac{2(3s-2)^2}{p_3(s)}.
\]
The gain reaches its unique maximum of $4$ at $s=2/3$. For
$0<\delta<4$, the first positive solution of $G(s)=\delta$
gives the radius by Theorem~\ref{thm:lq-radius}. At $\delta=4$
even the most profitable coalition can only match the tolerance.
Consequently,
\[
 R^\delta=
 \begin{cases}
 \dfrac{2\sqrt{\delta}}{3(\sqrt{\delta}+\sqrt{4-\delta})},
       &0\leq\delta<4,\\[4pt]
 1,    &\delta\geq4.
 \end{cases}
\]

The same mass $s=2/3$ minimizes the cost of any prescribed
displacement size, since
$p_3(s)/(2s^2)=9/4+(1/s-3/2)^2$. Hence
\[
 \min_{0<s\leq1} F_s(-\rho e)
 =\frac94\left(\rho-\frac43\right)^2-4.
\]
Solving the strict inequality $F_{2/3}(-\rho e)<-\delta$ gives
\begin{equation}
 D^\delta(1)=
 \begin{cases}
 (4+2\sqrt{4-\delta})/3,&0\leq\delta<4,\\
 0,&\delta\geq4.
 \end{cases}
 \label{eq:scalar-continuum-displacement}
\end{equation}
Thus, as $\delta\uparrow4$, the radius tends to $2/3$ and the
supremum of profitable displacements tends to $4/3$. At $\delta=4$
the radius jumps to one and the displacement drops to zero.
\end{trackingexample}

\section[Finite-player Nash equilibria]{The finite tracking game and its Nash equilibria}
\label{sec:finite-tracking}

We now introduce the $N$-player game. The population mean in the
tracking cost is replaced by the empirical mean of the players'
states. Thus, when choosing her control, each player takes into
account her own influence on the target. We specify the dynamics,
the cost, and the information available to each player in
Subsection~\ref{subsec:finite-tracking-model}. In
Subsection~\ref{subsec:main-finite-equilibrium} we characterize the
Nash equilibria and establish rates of convergence to the MFNE.
The proofs are given in Section~\ref{sec:proof-finite-equilibrium}.

\subsection[Dynamics, costs, and information]{Dynamics, costs, and private information}
\label{subsec:finite-tracking-model}

We use the coefficients and initial law of
Subsection~\ref{subsec:tracking-model}. Throughout the comparison,
Cases~\ref{case:tracking-none}--\ref{case:tracking-different} refer to
the continuum equilibrium mean $m^*$.

For each integer $N\geq1$, let $(\zeta^{N,i},W^{N,i})$,
$1\leq i\leq N$, be independent copies of $(\zeta,W)$.
Player $i$'s private filtration $\mathbb F^{N,i}$ is the usual
augmentation of $(\sigma(\zeta^{N,i},W_u^{N,i}:0\leq u\leq t))_{0\leq t\leq T}$. Denote the control profile by
$\boldsymbol\alpha^N=(\alpha^{N,1},\ldots,\alpha^{N,N})$.
The finite dynamics are
\begin{equation}
 \dd X_t^{N,i}=(A_tX_t^{N,i}+B_t\alpha_t^{N,i}+b_t)\dd t
                +\Sigma_t\dd W_t^{N,i},
 \qquad X_0^{N,i}=\zeta^{N,i}.
 \label{eq:finite-tracking-dynamics}
\end{equation}
The players interact through the empirical mean
\begin{equation}
 \overline X_t^N:=\frac1N\sum_{j=1}^N X_t^{N,j}.
 \label{eq:finite-empirical-distribution}
\end{equation}
Player $i$'s state enters her own target $r\overline X_t^N$
with weight $r/N$.
Player $i$ minimizes
\begin{align}
 J_r^{N,i}(\boldsymbol\alpha^{N})
 :=\E\bigg[&\int_0^T\bigg(
  \frac12(\alpha_t^{N,i})^{\mathsf T}R_t\alpha_t^{N,i}
  +\frac12(X_t^{N,i})^{\mathsf T}Q_tX_t^{N,i}
  \notag\\
 &\qquad
  +\frac\gamma2(X_t^{N,i}-r\overline X_t^N)^{\mathsf T}C_t
                    (X_t^{N,i}-r\overline X_t^N)
  -f_t^{\mathsf T}X_t^{N,i}\bigg)\dd t\notag\\
 &\quad+\frac12(X_T^{N,i})^{\mathsf T}HX_T^{N,i}-h^{\mathsf T}X_T^{N,i}\bigg].
 \label{eq:finite-tracking-cost}
\end{align}
\paragraph{Admissible controls and equilibrium.}
Each admissible control $\alpha^{N,i}$ is
$\mathbb F^{N,i}$-progressively measurable and satisfies
$\|\alpha^{N,i}\|_{\mathcal A}^2:=\E\int_0^T|\alpha_t^{N,i}|^2\dd t<\infty$.
Here we identify each control with its rule in $\mathcal A$ by writing
$\alpha_t^{N,i}=a_t(\zeta^{N,i},W^{N,i})$ for $a\in\mathcal A$.
Thus, a player may use her initial state and her Brownian motion
up to the current time. She observes neither the other players'
states nor the empirical mean. We consider decentralized open-loop
Nash equilibria. In particular, when a player deviates, the other
players keep their control processes fixed. Although the equilibrium
controls in Proposition~\ref{prop:finite-tracking-equilibrium} are
affine functions of the players' current states, we allow deviations
adapted to the entire private filtration.

A profile $\boldsymbol\alpha^{N,*}$ is a {\it Nash equilibrium} if, for every
$i$ and every such $\beta^{N,i}$,
\[
 J_r^{N,i}(\boldsymbol\alpha^{N,*})\leq
 J_r^{N,i}(\boldsymbol\alpha^{N,\{i\},\beta}),
\]
where $(\boldsymbol\alpha^{N,\{i\},\beta})_i=\beta^{N,i}$ and
$(\boldsymbol\alpha^{N,\{i\},\beta})_j=\alpha^{N,j,*}$ for $j\ne i$.
For any admissible control $a$ of player $i$, let $X^{N,i,a}$ solve
\eqref{eq:finite-tracking-dynamics} with $\alpha^{N,i}=a$.
Write $\alpha^{N,i,*}:=(\boldsymbol\alpha^{N,*})_i$,
$X^{N,i,*}:=X^{N,i,\alpha^{N,i,*}}$, and
$\overline X_t^{N,*}=N^{-1}\sum_{j=1}^N X_t^{N,j,*}$ for the random
empirical mean at equilibrium.

\subsection[Equilibria and convergence]{Finite Nash equilibria and their convergence}
\label{subsec:main-finite-equilibrium}

Fix the controls of all players other than player $i$. A change
$z$ in her state changes the empirical mean by $z/N$ and hence her
tracking error $X^{N,i}-r\overline X^N$ by $(1-r/N)z$. Consequently,
the matrix in the quadratic state cost in her best-response problem
is $Q_t+\gamma(1-r/N)^2C_t$. This accounts for the difference
between the Riccati equations in the two games.

Set
\begin{equation}
\begin{aligned}
 c_N:=1-\frac rN,
 \qquad
 \omega_N:=\frac{\theta_r}{N}c_N,
 \qquad
 \varepsilon_N:=\gamma(1-c_N^2),\\
  \chi_N:=\frac{\theta_r}{N},
 \qquad
 \theta_{r,N}:=\gamma\bigl[1+(r-1)c_N\bigr].
 \end{aligned}
 \label{eq:finite-tracking-parameters}
\end{equation}
With this notation, the change in the quadratic state cost is
described by $\varepsilon_N$, since
\[
 Q_t+\gamma c_N^2C_t=\overline Q_t-\varepsilon_N C_t.
\]
Each of the other players' mean states enters the best-response
equation of player $i$ with coefficient $\omega_N$. Averaging these
equations over $i$, we obtain an equation with coefficient
$\theta_{r,N}$. Subtracting the average from each equation, we obtain
an equation with coefficient $\chi_N$. Indeed,
\begin{equation}
 \theta_{r,N}=\varepsilon_N+(N-1)\omega_N,
 \qquad
 \varepsilon_N-\omega_N=\chi_N,
 \qquad
 \theta_{r,N}=\theta_r+O(N^{-1}).
 \label{eq:finite-parameter-identities}
\end{equation}
Whenever $\varepsilon_N<\Lambda_0$,
Proposition~\ref{prop:subcritical-forward-riccati} gives a unique
bounded symmetric solution $P^N$ of
\begin{equation}
 -\dot{P^N}=A^{\mathsf T}{P^N}+{P^N}A-{P^N}D{P^N}
             +Q+\gamma c_N^2C,
 \qquad {P_T^N}=H.
 \label{eq:finite-tracking-riccati}
\end{equation}
Thus $P^N=S^{\varepsilon_N}$. As in the continuum game,
this Riccati matrix determines the centered part of the
equilibrium control. In \eqref{eq:finite-tracking-control},
it multiplies the deviation of player $i$'s state from its
expectation $m_t^{N,*}$.
\begin{proposition}[Decentralized equilibrium]
\label{prop:finite-tracking-equilibrium}
Assume \textup{(\ref{ass:A1})}--\textup{(\ref{ass:A3})}, $N>r$, and
\begin{equation}
 \varepsilon_N<\Lambda_0.
 \label{eq:finite-coercivity-condition}
\end{equation}
Then each player's cost is strictly convex in her control when the
other players' controls are fixed. In any decentralized open-loop
Nash equilibrium, the mean state $\mu_t^{N,i}:=\E[X_t^{N,i,*}]$ of
player $i$ satisfies
\begin{equation}
 \mathfrak a(\mu^{N,i}-q,z)-\varepsilon_N\mathfrak b(\mu^{N,i},z)
 =\omega_N\sum_{j\ne i}\mathfrak b(\mu^{N,j},z)+\mathcal L_0(z),
 \qquad z\in\mathcal H.
 \label{eq:finite-tracking-mean-system}
\end{equation}
All player means coincide. Their common value
$m_t^{N,*}:=\E[\overline X_t^{N,*}]$ is deterministic and satisfies
\begin{equation}
 (\mathfrak a-\theta_{r,N}\mathfrak b)(m^{N,*}-q,z)
 =\mathcal L_{\theta_{r,N}}(z),
 \qquad z\in\mathcal H.
 \label{eq:finite-tracking-consensus-equation}
\end{equation}
Consequently, if
$\theta_{r,N}\notin\{\Lambda_n:n\geq0\}$, there is a unique
decentralized open-loop Nash equilibrium, and it is given by
\begin{equation}
 \alpha_t^{N,i,*}
 =-R_t^{-1}B_t^{\mathsf T}{P_t^N}
       (X_t^{N,i,*}-m_t^{N,*})
  +R_t^{-1}B_t^{\mathsf T}D_t^{-1}
       (\dot m_t^{N,*}-A_tm_t^{N,*}-b_t).
 \label{eq:finite-tracking-control}
\end{equation}
If $\theta_{r,N}=\Lambda_n$ for some $n$, a decentralized open-loop
Nash equilibrium exists if and only if $\mathcal L_{\theta_{r,N}}$
vanishes on $\mathcal E_{\theta_{r,N}}$. In this case, all common
equilibrium means are obtained by adding an arbitrary element of
$\mathcal E_{\theta_{r,N}}$ to a particular solution of
\eqref{eq:finite-tracking-consensus-equation}.

If $Q\succeq0$, each player's optimization problem is strictly
convex for every $N>r$. If, in addition, $0\leq r\leq1$, the
equilibrium is unique for every such $N$.
\end{proposition}

\begin{remark}
For fixed $r$ and $\gamma$, \eqref{eq:finite-coercivity-condition}
holds for all sufficiently large $N$, since $\varepsilon_N\to0$
and $\Lambda_0>0$. To compare Proposition~\ref{prop:finite-tracking-equilibrium}
with the continuum results, we distinguish individual optimization
from consistency.

\emph{Individual optimization.}
In the MFG, a player takes the mean as given and has a unique
best response by Proposition~\ref{prop:riccati-best-response}.
Her influence on the target in the finite game changes the
quadratic form for displacements of her mean from $\mathfrak a$
to $\mathfrak a-\varepsilon_N\mathfrak b$. The condition
$\varepsilon_N<\Lambda_0$ keeps this form coercive.
The control in \eqref{eq:finite-tracking-control} has the same
form as in \eqref{eq:resonant-control}, with $P$, $X^*$ and $m^*$
replaced by $P^N$, $X^{N,i,*}$ and $m^{N,*}$, respectively.

\emph{Consistency.}
Once the players' means agree, their common mean solves
\eqref{eq:finite-tracking-consensus-equation}. This is the continuum
equation \eqref{eq:riccati-mfg-weak-equation} with $\theta_r$
replaced by $\theta_{r,N}$ on both sides. Hence the same spectrum
determines uniqueness in both games, and the same compatibility
condition in Proposition~\ref{prop:lq-mfe} applies at resonance.
For instance, if $Q\succeq0$ and $0\leq r\leq1$, both couplings
are at most $\gamma<\Lambda_0$ by \eqref{eq:positive-Q-spectrum-shift},
so both games have a unique equilibrium for $N>r$.
\end{remark}

We now compute the first-order correction to the equilibrium
mean in Example~\ref{ex:running-tracking}. We return to this
calculation in Subsection~\ref{subsec:main-finite-radii} to show
why the finite-player radius fails to converge to the continuum
radius at $\delta=4$.

\begin{trackingcontinuation}[continued, the finite-player equilibrium mean]
\label{ex:finite-mean-correction}
In \eqref{eq:finite-tracking-consensus-equation}, the finite coupling
is $\theta_{r,N}=3-6/N$. For $N>6$ it lies strictly between the
first two eigenvalues. Writing $m^{N,*}=a_Ne$ gives
\begin{equation}
 (2-3+6/N)a_N=-1,\qquad
 m^{N,*}=\frac{e}{1-6/N}=\left(1+\frac6N+O(N^{-2})\right)e.
 \label{eq:scalar-finite-mean}
\end{equation}
In particular, $N(m^{N,*}-m^*)\to6e$ in $H^1$.
\end{trackingcontinuation}

We now compare the equilibrium states and controls in the two games.
To this end, for each $i$ we construct a copy $(X^{i,*},\alpha^{i,*})$
of the state and control of the representative player at the MFNE
on player $i$'s private input, i.e.,
$(X^{i,*},\alpha^{i,*}):=(X^*,\alpha^*)(\zeta^{N,i},W^{N,i})$. Recall that $m^{N,*}$ and $m^*$ denote
the expected empirical mean and the mean of the representative
player, respectively, and that $P^N$ and $P$ are the corresponding
solutions of the Riccati equations.

\begin{theorem}[Equilibrium convergence away from resonance]
\label{thm:finite-tracking-convergence}
Assume \textup{(\ref{ass:A1})}--\textup{(\ref{ass:A3})} and
$\theta_r\notin\{\Lambda_n:n\geq0\}$.  Let
$(\boldsymbol\alpha^*,m^*)$ be the unique tracking MFNE.  There are constants
$N_0$ and $K<\infty$ such that, for all $N\geq N_0$, the finite game has a unique Nash equilibrium. Using the same private input in the finite and continuum systems gives
\begin{align}
 \|{P^N}-P\|_{L^\infty}+\|m^{N,*}-m^*\|_{H^1}&\leq\frac KN,
 \label{eq:finite-tracking-coefficient-convergence}\\
 \E\sup_{t\leq T}|X_t^{N,i,*}-X_t^{i,*}|^2
 +\E\int_0^T|\alpha_t^{N,i,*}-\alpha_t^{i,*}|^2\dd t
 &\leq\frac K{N^2},
 \label{eq:finite-tracking-player-convergence}\\
 \E\sup_{t\leq T}|\overline X_t^{N,*}-m_t^*|^2
 &\leq\frac KN.
 \label{eq:finite-tracking-empirical-convergence}
\end{align}
For $1\leq k\leq N$, define the squared $2$-Wasserstein distance on
$C([0,T];\R^d)^k$ by
\[
 \mathcal W_{2,k}^2:=
 \inf_{\pi}\int d_k(\boldsymbol x,\boldsymbol y)^2
        \,\pi(\dd\boldsymbol x,\dd\boldsymbol y),
 \qquad d_k(\boldsymbol x,\boldsymbol y)^2
 :=\sum_{i=1}^k\sup_{t\leq T}|x_t^i-y_t^i|^2,
\]
where $\pi$ ranges over all couplings of
$\mathcal L(X^{N,1,*},\ldots,X^{N,k,*})$ and
$\mathcal L(X^{1,*})^{\otimes k}$.
The same coupling yields propagation of chaos with the estimate
$\mathcal W_{2,k}^2\leq Kk/N^2$. If $r=1$, then $m^{N,*}=m^*$
for every $N$ covered by the theorem.
\end{theorem}

\addtocontents{toc}{\protect\columnbreak}
\section[Coalitional robustness]{Coalitional robustness in finite-player games}
\label{sec:finite-coalitions}

In this section we study how the gains from joint deviations depend
on the number of players in the coalition and on the size of the
population. We introduce the blocking criteria in
Subsection~\ref{subsec:finite-blocking} and show in
Subsection~\ref{subsec:finite-pair-deviations} that, under an
additional assumption on the noise, any two players can profit
from a joint deviation. In Subsection~\ref{subsec:main-finite-gains}
we compute the least average change in cost for a prescribed change
in the expected empirical mean. We use this representation to compare
the robustness radii in Subsection~\ref{subsec:main-finite-radii}
and the profitable mean displacements in
Subsection~\ref{subsec:main-finite-displacement}. 
The proofs are given in
Section~\ref{sec:proof-finite-comparisons}.
In the estimates below, $C$ denotes a positive constant independent
of $N$ and $k$ that may change from line to line. A subscript $\kappa$
in $C_\kappa$ or $O_\kappa(\cdot)$ allows dependence on the mass bound $\kappa$.

\subsection[Deviations and the robustness radius]{Coalitional deviations and the robustness radius}
\label{subsec:finite-blocking}

Let $\boldsymbol\alpha^{N,*}$ be a Nash equilibrium and let
$S\subseteq\{1,\ldots,N\}$ be a coalition of size $k\geq1$.
Its mass is $s=k/N$. The members of $S$ may agree in advance on
their control rules. As in Subsection~\ref{subsec:finite-tracking-model},
each member uses only her private information. In particular, the
members do not share their observations or have access to a common
source of randomization.

The admissible deviations of $S$ form the set
\[
 \mathcal A_S^N:=
 \bigl\{(a^i(\zeta^{N,i},W^{N,i}))_{i\in S}:
     a^i\in\mathcal A\text{ for every }i\in S\bigr\}.
\]
For $\boldsymbol\beta=(\beta^{N,i})_{i\in S}\in\mathcal A_S^N$,
the resulting profile is
\[
 (\boldsymbol\alpha^{N,S,\beta})_j:=
 \begin{cases}
 \beta^{N,j},&j\in S,\\
 \alpha^{N,j,*},&j\notin S.
 \end{cases}
\]
The change in the cost of player $i\in S$ and the average change
over the members of $S$ are given, respectively, by
\[
 \Delta^{N,i}(\boldsymbol\beta):=J_r^{N,i}(\boldsymbol\alpha^{N,S,\beta})
                      -J_r^{N,i}(\boldsymbol\alpha^{N,*}),\qquad
 \overline\Delta_S^N(\boldsymbol\beta):=\frac1k\sum_{i\in S}\Delta^{N,i}(\boldsymbol\beta).
\]
In evaluating the first cost, we recompute the empirical mean under
$\boldsymbol\alpha^{N,S,\beta}$. We omit the dependence on the
deviation when it is clear from the context. Fix $\delta\geq0$.
We say that $S$ blocks the equilibrium at tolerance $\delta$ under
one of the following criteria if some $\boldsymbol\beta\in\mathcal A_S^N$
satisfies the corresponding condition below.
\begin{align*}
 \text{Aumann-strict }(\mathrm A)\quad
   &\Delta^{N,i}<-\delta \quad\text{for every }i\in S,\\
 \text{Pareto }(\mathrm P)\quad
   &\overline\Delta_S^N<-\delta \quad\text{and}\quad
       \Delta^{N,i}\leq0\quad\text{for every }i\in S,\\
 \text{Aggregate }(\mathrm{TU})\quad
   &\overline\Delta_S^N<-\delta .
\end{align*}
For $\mathsf X\in\{\mathrm A,\mathrm P,\mathrm{TU}\}$, we say that
the equilibrium is \emph{$j$-strong at tolerance $\delta$} under
criterion $\mathsf X$ if no coalition of at most $j$ players blocks
it. Set
\[
 K_{\mathsf X,N}^{\delta}:=
 \max\{j\in\{0,\ldots,N\}:\boldsymbol\alpha^{N,*}
 \text{ is $j$-strong under $\mathsf X$ at tolerance $\delta$}\}.
\] We define the \emph{robustness radius} by
\begin{equation}
 \cR_{\mathsf X,N}^{\delta}:=K_{\mathsf X,N}^{\delta}/N,
 \qquad \cR_{\mathsf X,N}:=\cR_{\mathsf X,N}^{0},
 \qquad K_{\mathsf X,N}:=K_{\mathsf X,N}^{0}.
 \label{eq:finite-tracking-radius-definitions}
\end{equation}

Since a unilateral deviation cannot reduce a player's cost, we
have $K_{\mathsf X,N}^{\delta}\geq1$. If $k$ is the smallest size
of a blocking coalition, the equilibrium is $(k-1)$-strong and
fails to be $k$-strong. Its radius is therefore $(k-1)/N$.
If no coalition blocks, the radius is one.

\subsection[Pair deviations at zero tolerance]{Pair deviations at zero gain tolerance}
\label{subsec:finite-pair-deviations}

We first consider deviations for which every strictly positive gain
counts, i.e., $\delta=0$. To construct a deviation that benefits both
members of a pair, we impose the following additional assumption.
\begin{enumerate}[label=\textup{(A\arabic*)},ref=A\arabic*,start=4]
 \item \label{ass:A4}For some $\sigma_0>0$ and every $t\in[0,T]$,
       $\Sigma_t\Sigma_t^{\mathsf T}\succeq\sigma_0^2 I_d$.
\end{enumerate}
When $r>0$, this assumption allows each player to reduce the
contribution of her own fluctuations to the other player's tracking
cost. Each player can do so using only her own private information.

\begin{theorem}[Pairwise blocking at zero gain tolerance]
\label{thm:finite-tracking-radius}
Assume \textup{(\ref{ass:A1})}--\textup{(\ref{ass:A4})}, let $r>0$, and let
$N\geq2$ satisfy $N>r$ and $\varepsilon_N<\Lambda_0$.
Suppose that $\boldsymbol\alpha^{N,*}$ is a symmetric decentralized
open-loop Nash equilibrium of the game
\eqref{eq:finite-tracking-dynamics}--\eqref{eq:finite-tracking-cost}.
Then any two players can strictly reduce both of their expected costs
by a joint deviation adapted to their respective private filtrations.
Moreover, for any nonempty open interval $J\subset(0,T)$, they can
choose the deviation so that both players' controls and states remain
unchanged outside $J$. Consequently, for every
$\mathsf X\in\{\mathrm A,\mathrm P,\mathrm{TU}\}$,
\begin{equation}
 K_{\mathsf X,N}=1,
 \qquad
 \cR_{\mathsf X,N}=\frac1N
 .
 \label{eq:finite-tracking-radii}
\end{equation}
Indeed, a pair is the smallest coalition that can block under any
of the three criteria.
\end{theorem}

We combine this result with
Theorem~\ref{thm:finite-tracking-convergence}. Suppose that $r>0$
and that $\theta_r$ lies outside the spectrum. For all sufficiently
large $N$, the Nash equilibrium is unique and hence symmetric, since
the game is invariant under permutations of the players. Moreover,
$N>r$ and $\varepsilon_N<\Lambda_0$. Thus, under
\textup{(\ref{ass:A4})}, Theorem~\ref{thm:finite-tracking-radius}
applies. Comparing its conclusion with Theorem~\ref{thm:lq-radius}
gives the following result.

\begin{corollary}[Zero-tolerance radii need not converge]
\label{cor:tracking-radius-nonconvergence}
Assume \textup{(\ref{ass:A1})}--\textup{(\ref{ass:A4})}, $r>0$,
and $\theta_r\notin\{\Lambda_n:n\geq0\}$. The Nash equilibria converge to the MFNE with the estimates
\eqref{eq:finite-tracking-coefficient-convergence}--\eqref{eq:finite-tracking-empirical-convergence}.
For all sufficiently large $N$ their robustness radii satisfy
\[
 \cR_{\mathsf X,N}=\frac1N,
 \qquad \mathsf X\in\{\mathrm A,\mathrm P,\mathrm{TU}\}.
\]
In particular, we have the following two cases.
\begin{enumerate}[label=\textup{(\roman*)}]
 \item In \trackingcase{equal}, the finite-player radius tends to
       zero, whereas the continuum radius is
       $\cR_r^*>0$, given by \eqref{eq:tracking-critical-radius}.
       If $Q\succeq0$, then $\cR_r^*=1$.
 \item In \trackingcase{different}, the finite-player radius converges
       to the continuum radius, which is zero.
\end{enumerate}
\end{corollary}

When $r=0$, the empirical mean drops out of
\eqref{eq:finite-tracking-cost}. Each player's Nash control therefore
minimizes her cost regardless of the other players' controls. For any
joint deviation by a coalition $S$, we have $\Delta^{N,i}\geq0$ for
every $i\in S$ and hence $\overline\Delta_S^N\geq0$. All three
blocking tests thus fail for every $\delta\geq0$.

\begin{corollary}[The decoupled finite game]
\label{cor:finite-tracking-decoupled}
Assume \textup{(\ref{ass:A1})}--\textup{(\ref{ass:A3})}.
If $r=0$, no coalition can block a Nash equilibrium at any tolerance
$\delta\geq0$. For every $N$ and every criterion $\mathsf X$, we have
\[
 K_{\mathsf X,N}^\delta=N,\qquad
 \cR_{\mathsf X,N}^\delta=1\quad(\delta\geq0),
 \qquad \mathsf X\in\{\mathrm A,\mathrm P,\mathrm{TU}\}.
\]
\end{corollary}

In \trackingcase{equal}, suppose that \textup{(\ref{ass:A4})}
holds and that $\theta_r$ lies outside the spectrum. By
Corollary~\ref{cor:tracking-radius-nonconvergence}, the finite
radius tends to zero when every strict gain counts, even though
$\cR_r^*>0$. Requiring a gain greater than $1/N$ already restores
convergence to $\cR_r^*$. More generally, in
Subsection~\ref{subsubsec:vanishing-tolerance} we prove convergence
whenever $\delta_N\to0$ and $N^2\delta_N\to\infty$.
The key estimate in Subsection~\ref{subsec:main-finite-gains}
bounds the average gain per member by $C/N^2$ uniformly over all
coalitions of mass at most $\cR_r^*$. Since $C/N^2<\delta_N$ for
all sufficiently large $N$, no such coalition can block.

\subsection[Gains at a prescribed displacement]{Coalition gains at a prescribed mean displacement}
\label{subsec:main-finite-gains}

The pair in Theorem~\ref{thm:finite-tracking-radius} profits by
reducing fluctuations in the tracking target while leaving the
expected empirical mean unchanged. A coalition may also profit
by changing the expected empirical mean itself. To separate
these two effects, we fix the coalition size and determine the
least average change in cost for each prescribed displacement
of the expected empirical mean.

This calculation serves three purposes. First, optimizing over
all displacements determines the maximal average gain of a
coalition of a given size. Second, comparing this gain with its
continuum counterpart allows us to study the convergence of the
robustness radii. In particular, a uniform bound on the gains
of coalitions whose mass does not exceed the continuum radius
provides a sufficient condition on the tolerance for recovering
this radius in the finite-player limit. Third, by considering
all displacements for which the gain exceeds a prescribed
tolerance, we determine how far a coalition can move the
expected empirical mean while profiting.

As in the continuum game, the next proposition shows that, for
each prescribed displacement, a single joint deviation gives
every member the maximal average gain. Consequently, the same
representation applies to all three blocking criteria.

Fix a coalition $S$ of size $k$ and a deviation
$\boldsymbol\beta\in\mathcal A_S^N$. Since players outside $S$ keep their controls
and private inputs, their states remain unchanged. Thus the empirical
mean under $\boldsymbol\alpha^{N,S,\beta}$ is
\[
 \overline X_t^{N,\mathrm{dev}}:=
 \overline X_t^{N,*}+\frac1N\sum_{i\in S}
 \bigl(X_t^{N,i,\beta^{N,i}}-X_t^{N,i,*}\bigr).
\] 
Define the {\it displacement of the expected empirical mean}
and the {\it maximal average gain}, respectively, by
\begin{align}
 M^N(S,\boldsymbol\beta)
   &:=\E[\overline X^{N,\mathrm{dev}}]-m^{N,*}\in\mathcal H,
       \label{eq:finite-mean-displacement}\\
 G_N(S)&:=\sup_{\boldsymbol\beta\in\mathcal A_S^N}
      \bigl[-\overline\Delta_S^N(\boldsymbol\beta)\bigr].
       \label{eq:finite-gain-def}
\end{align}
The displacement belongs to $\mathcal H$ since the initial
conditions and Brownian inputs remain unchanged and the control
increments are square-integrable. Under the assumptions of the
next proposition, \mbox{$G_N(S)$} depends on \mbox{$S$} only through its
size \mbox{$k$}, and we therefore write \mbox{$G_N(k):=G_N(S)$}.

\begin{proposition}[Finite cost at a prescribed mean displacement]
\label{prop:finite-prescribed-impact}
Assume \textup{(\ref{ass:A1})}--\textup{(\ref{ass:A3})} and
$\theta_r\notin\{\Lambda_n:n\geq0\}$.
For all sufficiently large $N$ and every $1\leq k\leq N$, there
exists a constant $g_{N,k}$, independent of the displacement $M$,
satisfying
\begin{equation}
 0\leq g_{N,k}\leq\frac{C(k-1)^2}{N^4}.
 \label{eq:finite-impact-noise}
\end{equation}
Set $s=k/N$, $\lambda_s=\gamma(2rs-r^2s^2)$, and
$c_r=\theta_r(r-1)$. For every coalition $S$ of size $k$ and
every prescribed displacement $M\in\mathcal H$, the least
average change in cost is given by
\begin{equation}
 \begin{aligned}
 F_{N,k}(M)
 &:=\min_{\substack{\boldsymbol\beta\in\mathcal A_S^N\\
         M^N(S,\boldsymbol\beta)=M}}
         \overline\Delta_S^N(\boldsymbol\beta)\\
 &=
 \frac{\mathfrak a(M,M)-\lambda_s\mathfrak b(M,M)}{2s^2}
 +c_r\left(1-\frac1k\right)\mathfrak b(m^{N,*},M)-g_{N,k}.
 \end{aligned}
 \label{eq:finite-impact-expansion}
\end{equation}
Moreover, there exists a joint deviation producing $M$ for which
every member incurs the same cost change $F_{N,k}(M)$.
Consequently, under each of the three blocking criteria, a
coalition of size $k$ can induce the displacement $M$ through
a $\delta$-block if and only if $F_{N,k}(M)<-\delta$.

The maximal average gain is therefore
\[
 G_N(k)=\sup_{M\in\mathcal H}[-F_{N,k}(M)]\in[0,+\infty].
\]
In particular, a mass bound $\kappa\in[0,1]$ is protected at
tolerance $\delta$ if and only if
\[
 G_N(k)\leq\delta
 \qquad\text{for every }1\leq k\leq\lfloor N\kappa\rfloor.
\]
\end{proposition}

Comparing \eqref{eq:finite-impact-expansion} with
\eqref{eq:impact-at-mean}, we see that the quadratic term in $M$
is the same in the two games at mass $s=k/N$. The factor $1-1/k$
in the linear term reflects Nash optimality. To first order, a
change in one member's control affects the costs of the other
$k-1$ members only. Finally, setting $M=0$ gives $F_{N,k}(0)=-g_{N,k}$.
Thus, $g_{N,k}$ is the maximal average gain obtainable by changing
the fluctuations of the empirical mean while keeping its expectation
fixed. In particular, $g_{N,1}=0$. 

In \trackingcase{different}, Proposition~\ref{prop:finite-prescribed-impact}
also shows that any two players can profit at zero tolerance without
\textup{(\ref{ass:A4})}. Indeed, choose $z\in\mathcal H$ such that
$\mathfrak b(m^*,z)\ne0$. Such a $z$ exists since $m^*\not\equiv0$
and $\mathcal H$ is dense in $L^2$. By
\eqref{eq:finite-tracking-coefficient-convergence},
$\mathfrak b(m^{N,*},z)\ne0$ for all sufficiently large $N$.
For $k=2$ and $M=\varepsilon z$, the coefficient of $\varepsilon$
in \eqref{eq:finite-impact-expansion} is therefore
$\tfrac12 c_r\mathfrak b(m^{N,*},z)\ne0$. Since
$F_{N,2}(0)=-g_{N,2}\leq0$, we may choose the sign of $\varepsilon$
and then its magnitude sufficiently small so that
$F_{N,2}(\varepsilon z)<0$. Both players attain this cost change
in the same deviation. As a single player cannot profit, the
robustness radius is $1/N$ under all three criteria.

\begin{trackingcontinuation}[continued, the gain of a coalition of $k$ players]
\label{ex:finite-scalar-gain}
Set $s=k/N$ and substitute $m^{N,*}=e/(1-6/N)$
from \eqref{eq:scalar-finite-mean} into
\eqref{eq:finite-impact-expansion}. As in the continuum,
the least cost at a given displacement size $\rho$ is attained
at $M=-\rho e$. For all sufficiently large $N$,
\[
 F_{N,k}(-\rho e)
 =\frac{p_3(s)}{2s^2}\rho^2
 -6\frac{1-1/k}{1-6/N}\rho-g_{N,k}.
\]
Minimizing over $\rho\geq0$ gives
\begin{align}
 M_{N,k}=-\frac{6s(s-1/N)}{(1-6/N)p_3(s)}\,e,\qquad
 G_N(k)=\left(\frac{1-1/k}{1-6/N}\right)^2G(s)+g_{N,k}.\label{eq:G_N(k)}
\end{align}
The factors $1-1/k$ and $(1-6/N)^{-1}$ have opposite effects on
the gain from moving the mean. The additional gain $g_{N,k}$ from
changing the fluctuations is $O(N^{-2})$ uniformly in $k$.
\end{trackingcontinuation}

We next consider \trackingcase{equal} and assume that $\theta_r$
lies outside the spectrum. We first show that, for all sufficiently
large $N$,
\begin{equation}
 (1-r)m^{N,*}\equiv0.
 \label{eq:finite-matched-mean}
\end{equation}
This is immediate when $r=1$. Otherwise, $(1-r)m^*\equiv0$
implies $m^*\equiv0$, so $-q\in\mathcal H$. By
\eqref{eq:affine-source}, substituting the zero mean into
\eqref{eq:riccati-mfg-weak-equation} and
\eqref{eq:finite-tracking-consensus-equation} gives
\[
 \mathfrak a(-q,z)+\theta\mathfrak b(q,z)
 =\mathcal L_0(z)+\theta\mathfrak b(q,z),
 \qquad z\in\mathcal H,
\]
with $\theta=\theta_r$ and $\theta=\theta_{r,N}$, respectively.
The terms involving $\theta$ cancel. Thus the zero mean solves
the finite equation as well. By uniqueness for all sufficiently
large $N$ (Theorem~\ref{thm:finite-tracking-convergence}), we
obtain $m^{N,*}\equiv0$.

Since $c_r=\theta_r(r-1)$, \eqref{eq:finite-matched-mean}
eliminates the linear term in \eqref{eq:finite-impact-expansion}.
For $s=k/N\leq\cR_r^*$, \eqref{eq:tracking-critical-radius}
gives $p_r(s)\geq0$. The variational characterization of
$\Lambda_0$ therefore yields
\[
 F_{N,k}(M)-F_{N,k}(0)
 =\frac{\mathfrak a(M,M)-\lambda_s\mathfrak b(M,M)}{2s^2}
 \geq\frac{p_r(s)}{2s^2}\mathfrak b(M,M)\geq0.
\]
Thus a coalition can attain its maximal average gain without
changing the expected empirical mean. In particular,
$G_N(k)=-F_{N,k}(0)=g_{N,k}$, and \eqref{eq:finite-impact-noise}
gives the following bound.

\begin{corollary}[Uniform gain bound up to the continuum radius]
\label{cor:finite-subcritical-gain}
\label{lem:finite-subcritical-gain}
Assume \textup{(\ref{ass:A1})}--\textup{(\ref{ass:A3})} and
$\theta_r\notin\{\Lambda_n:n\geq0\}$.
Suppose that \trackingcase{equal} holds.
For all sufficiently large $N$, every admissible deviation by a
coalition $S$ of size $k$ with $s=k/N\leq\cR_r^*$ satisfies
\begin{equation}
  -\overline\Delta_S^N\leq G_N(k)=g_{N,k}
        \leq\frac{C(k-1)^2}{N^4}\leq\frac C{N^2}.
 \label{eq:finite-subcritical-gain}
\end{equation}
The bound is uniform in $k$, including at the endpoint.
The maximum $G_N(k)$ is attained at $M=0$.
\end{corollary}

In particular, in \trackingcase{equal}, when $2/N\leq\cR_r^*$, a pair's
maximal gain per member is $O(N^{-4})$. For $k$ proportional to $N$
with $k/N\leq\cR_r^*$,
the bound is $O(N^{-2})$. This distinction explains why the size of
the first profitable coalition at zero tolerance does not determine
the tolerance needed to recover the continuum radius.

\subsection{Comparison of robustness radii}
\label{subsec:main-finite-radii}

We are now ready to state our main results on the convergence
of the robustness radii. In Theorem~\ref{thm:detectable-radius-convergence},
we let the finite-player tolerance $\delta_N$ tend to zero and
give conditions under which the finite radii converge to the
zero-tolerance radius $R^0$ of the MFG. In \trackingcase{equal},
Proposition~\ref{prop:finite-noise-scale} identifies the critical
tolerance scale under \textup{(\ref{ass:A4})}.

In Theorem~\ref{thm:finite-same-tolerance}, we impose the same
tolerance in both games and estimate the difference between
their robustness radii. This distinction is particularly relevant
in \trackingcase{different}, where the continuum radius vanishes
at zero tolerance, $R^0=0$, but is strictly positive at every
positive tolerance, $R^\delta>0$.
Proposition~\ref{prop:fixed-tolerance-bounds} addresses convergence
at an arbitrary fixed positive tolerance.

\subsubsection{A vanishing finite-player tolerance}
\label{subsubsec:vanishing-tolerance}
\begin{theorem}[Convergence of the radii at vanishing tolerances]
\label{thm:detectable-radius-convergence}
Assume \textup{(\ref{ass:A1})}--\textup{(\ref{ass:A3})}, fix $r\geq0$, and let $\theta_r\notin\{\Lambda_n:n\geq0\}$. Write $R_*=R^0$ for the common zero-tolerance continuum radius at the unique equilibrium mean $m^*$, as given by Theorem~\mbox{\ref{thm:lq-radius}}.
Let $(\delta_N)$ be any sequence of nonnegative tolerances
with $\delta_N\to0$. Only in \trackingcase{equal} do we impose
the additional condition
\begin{equation}
  N^2\delta_N\longrightarrow\infty.
 \label{eq:detectable-tolerance-scale}
\end{equation}
Then, for every $\mathsf X\in\{\mathrm A,\mathrm P,\mathrm{TU}\}$,
\begin{equation}
 \cR_{\mathsf X,N}^{\delta_N}
 \longrightarrow R_*
 ,
 \label{eq:detectable-radius-convergence}
\end{equation}
where, in terms of the equilibrium mean $m^*$ of the MFG, we have
\[
 R_*=\begin{cases}
   1,&\text{in \trackingcase{none}},\\
   \cR_r^*,&\text{in \trackingcase{equal}},\\
   0,&\text{in \trackingcase{different}},
 \end{cases}
\]
with $\cR_r^*$ from \eqref{eq:tracking-critical-radius}.
For example, one may take $\delta_N=N^{-1}$.
More precisely, if $R_*>0$, then for all sufficiently large $N$,
\begin{equation}
 \cR_{\mathsf X,N}^{\delta_N}
 =\frac{\lfloor NR_*\rfloor}{N}
 .
 \label{eq:detectable-radius-grid-rate}
\end{equation}
In \trackingcase{different}, the finite radii converge to zero
even for $\delta_N\equiv0$. For every $\delta_N\to0$ as above, the
same limit holds if deviations are confined to any fixed open interval
$J\subset(0,T)$ on which $m^*$ is not identically zero, with each
member's control and state path unchanged outside $J$.
\end{theorem}
When $R_*>0$, the error is eventually less than $1/N$. In particular,
when $R_*=1$ no coalition can block for all sufficiently large $N$.
In \trackingcase{none}, this holds for every $N$ and every tolerance
by Corollary~\ref{cor:finite-tracking-decoupled}.

In \trackingcase{different}, Theorem~\ref{thm:finite-tracking-radius}
already gives the exact radius $1/N$ at zero tolerance for all
sufficiently large $N$ under \textup{(\ref{ass:A4})}. The argument
following Proposition~\ref{prop:finite-prescribed-impact} gives
the same conclusion without \textup{(\ref{ass:A4})}. For a positive
tolerance $\delta_N\to0$, a pair's gain may fall below $\delta_N$.
We therefore fix an arbitrary fraction $s\in(0,1)$.
A coalition of $\lfloor Ns\rfloor$ players can give each member a
gain that converges to a strictly positive number. This gain eventually
exceeds $\delta_N$, however slowly $\delta_N$ tends to zero.
Since $s$ can be arbitrarily small, the limiting radius is zero.

Only in \trackingcase{equal} can the rate at which $\delta_N$
vanishes affect the limiting radius. In this case,
Theorem~\ref{thm:detectable-radius-convergence} recovers the continuum
radius up to rounding when $N^2\delta_N\to\infty$.
The next proposition shows that the scale $N^{-2}$ is sharp.
Under the additional assumption \textup{(\ref{ass:A4})}, a tolerance
of smaller order leads to a limiting radius of zero, whereas at
the scale $\delta_N=a/N^2$, the coefficient $a$ determines how much
of the continuum radius is recovered.

\begin{proposition}[Sharp tolerance scale for radius convergence]
\label{prop:finite-noise-scale}
\label{cor:finite-noise-scale}
Suppose that \textup{(\ref{ass:A1})}--\textup{(\ref{ass:A4})} and
$\theta_r\notin\{\Lambda_n:n\geq0\}$ hold. Suppose in addition that the continuum equilibrium falls in \trackingcase{equal}, and write $R_*=\cR_r^*$ for the continuum
radius. There is a constant $c_{\rm noise}>0$, given by
\eqref{eq:noise-constant}, such that for every blocking convention
and any sequence of finite tolerances $\delta_N\geq0$,
\[
N^2\delta_N\longrightarrow a\in[0,+\infty]
 \quad\Longrightarrow\quad
 \cR_{\mathsf X,N}^{\delta_N}\longrightarrow
 \min\{R_*,\sqrt{a/c_{\rm noise}}\}.
\]
Thus a tolerance of order $N^{-2}$ can already recover the
continuum radius. If $N^2\delta_N\to a<c_{\rm noise}R_*^2$, the
limiting radius is smaller.
\end{proposition}

\subsubsection{The same tolerance in both games}
For the comparison at the same tolerance, write
$R^\delta=\cR_{\mathsf X}^\delta(\boldsymbol\alpha^*)$ and
$R_N^\delta=\cR_{\mathsf X,N}^\delta$.
In \trackingcase{different}, the continuum radius tends to
zero with the tolerance. An error of order $1/N$ may then be large
compared with the radius itself. We therefore distinguish between
convergence of the difference to zero and convergence of the ratio
to one.

\begin{theorem}[Finite and continuum radii at the same gain tolerance]
\label{thm:finite-same-tolerance}
Assume \textup{(\ref{ass:A1})}--\textup{(\ref{ass:A3})}, fix $r\geq0$,
and let $\theta_r\notin\{\Lambda_n:n\geq0\}$. Consider the unique
Nash equilibrium for all sufficiently large $N$. The following
statements hold under each of the three blocking criteria.
\begin{enumerate}[label=\textup{(\roman*)}]
\item In \trackingcase{none}, $R_N^\delta=R^\delta=1$ for every
$\delta\geq0$. In \trackingcase{equal}, for
each fixed $\delta>0$ and all sufficiently large $N$,
\[
 R_N^\delta=\frac{\lfloor N R^\delta\rfloor}{N}.
\]
In \trackingcase{equal}, if
$\delta_N\to0$ and $N^2\delta_N\to\infty$, then
$R_N^{\delta_N}=\lfloor N R^{\delta_N}\rfloor/N$ for all large $N$.
\item In \trackingcase{different}, there exist
$\delta_0>0$, $C<\infty$, and $N_0$ such that
\begin{equation}
 |R_N^\delta-R^\delta|\leq C/N,
 \qquad 0\leq\delta\leq\delta_0,\quad N\geq N_0.
 \label{eq:same-tolerance-grid-error}
\end{equation}
Thus for every nonnegative sequence $\delta_N\to0$, including
$\delta_N\equiv0$, the absolute error is $O(N^{-1})$ and both radii
converge to zero, regardless of how fast the tolerance vanishes.

For relative convergence, suppose in addition that
$N^2\delta_N\to\infty$. Then
\[
 \frac{R_N^{\delta_N}}{R^{\delta_N}}\longrightarrow1.
\]
\end{enumerate}
\end{theorem}

In \trackingcase{different}, the condition $N^2\delta_N\to\infty$
in part~\textup{(ii)} ensures that the error of order $1/N$ is small
relative to $R^{\delta_N}$. Convergence of the finite radius to zero
requires only $\delta_N\to0$.

Indeed, by \eqref{eq:continuum-tolerance-radius},
$R^{\delta_N}=\sqrt{\delta_N/G_*}+O(\delta_N)$ for every
nonnegative sequence $\delta_N\to0$, since $R^0=0$.
Adding the $O(N^{-1})$ error from \eqref{eq:same-tolerance-grid-error}
gives the expansion below. If $N^2\delta_N\to\infty$, both error
terms are $o(\sqrt{\delta_N})$. Dividing by $\sqrt{\delta_N}$
then gives the limit in the corollary.
\begin{corollary}[Rate of radius convergence under mismatch]
\label{cor:zero-radius-gain-rate}
Assume \textup{(\ref{ass:A1})}--\textup{(\ref{ass:A3})} and
$\theta_r\notin\{\Lambda_n:n\geq0\}$. Suppose that
\trackingcase{different} holds and let $G_*>0$ be given by
\eqref{eq:continuum-small-coalition-gain}. For every nonnegative sequence
$\delta_N\to0$ and all three blocking criteria,
\[
 \cR_{\mathsf X,N}^{\delta_N}
 =\sqrt{\delta_N/G_*}+O(\delta_N+N^{-1}).
\]
In particular, if $N^2\delta_N\to\infty$, the ratio of the finite radius
to $\sqrt{\delta_N}$ tends to $1/\sqrt{G_*}$.
\end{corollary}

To see why the distinction matters, take
$\delta_N=N^{-3}$ in \trackingcase{different}. The continuum radius
satisfies $R^{\delta_N}\sim N^{-3/2}/\sqrt{G_*}$. A single player
cannot profit by deviating from a Nash equilibrium, so the finite
radius is at least $1/N$. Hence
\[
 \frac{R_N^{\delta_N}}{R^{\delta_N}}
 \geq \frac{1}{N R^{\delta_N}}
 \sim \sqrt{N G_*}\longrightarrow\infty.
\]
Thus the absolute error tends to zero while the ratio diverges.

We now fix a positive tolerance, which need not be small.
By Proposition~\ref{prop:continuum-radius-continuity}, the
continuum radius has at most countably many jumps. The next
proposition shows how such a jump can affect convergence.

\begin{proposition}[Radius convergence at a fixed positive gain tolerance]
\label{prop:fixed-tolerance-bounds}
Assume \textup{(\ref{ass:A1})}--\textup{(\ref{ass:A3})} and
$\theta_r\notin\{\Lambda_n:n\geq0\}$.
Fix $\delta>0$. For every blocking convention,
\[
 \lim_{\epsilon\downarrow0}R^{\delta-\epsilon}
 \leq\liminf_{N\to\infty}R_N^\delta
 \leq\limsup_{N\to\infty}R_N^\delta\leq R^\delta.
\]
Thus $R_N^\delta\to R^\delta$ whenever the continuum radius is
continuous from the left at $\delta$. By
Proposition~\ref{prop:continuum-radius-continuity}, this holds
for all but at most countably many positive tolerances.

In particular, in \trackingcase{none} and \trackingcase{equal},
$R^\delta$ is constant in $\delta$. In \trackingcase{different},
it is continuous at every $\delta>0$ if $0<r<1$, or if $r>1$
and $\theta_r<\Lambda_0$. In all these cases, the finite radii
therefore converge at every fixed positive tolerance.
\end{proposition}

\begin{remark}[The role of the gain tolerance]
\label{rem:why-detectable-coalitional-stability}
Suppose that \textup{(\ref{ass:A1})}--\textup{(\ref{ass:A4})} hold,
that $\theta_r$ lies outside the spectrum, and that
\trackingcase{equal} holds. The order in which we let the
population size grow and the gain tolerance vanish matters.
Indeed,
\[
 \lim_{\delta\downarrow0}\lim_{N\to\infty}R_N^\delta=R_*>0,
 \qquad
 \lim_{N\to\infty}\lim_{\delta\downarrow0}R_N^\delta=0.
\]
For every fixed $\delta>0$, Proposition~\ref{prop:fixed-tolerance-bounds}
gives $R_N^\delta\to R^\delta=R_*$. Conversely, fix a sufficiently
large $N$. By Theorem~\ref{thm:finite-tracking-radius}, a pair can
give both members a strictly positive gain. For every $\delta$
below the smaller of these two gains, the same pair blocks, while
no single player can profit. Hence
$\lim_{\delta\downarrow0}R_N^\delta=1/N$.

The distinction lies in the size of the gains. By
Corollary~\ref{cor:finite-subcritical-gain}, the maximal average
gain is $O(N^{-2})$ uniformly over all coalitions of mass at most
$R_*$. If $R_*<1$, a coalition of $\lfloor NR_*\rfloor+1$ members
can give every member an arbitrarily large gain for all sufficiently
large $N$. Thus any fixed positive tolerance eventually rules out
all blocks up to $R_*$ while still allowing a block at the next
grid point whenever it exists.
\end{remark}

\begin{trackingcontinuation}[continued, the jump at a fixed tolerance]
\label{ex:fixed-tolerance-jump}
At $\delta=4$, Proposition~\ref{prop:fixed-tolerance-bounds} implies that every limit point
of $R_N^4$ lies in $[2/3,1]$. We show that the finite radii converge
to the lower endpoint.

Choose $k$ nearest to $2N/3$ and set $s=k/N$. Since
$4-G(s)=2(3s-2)^2/p_3(s)$, rounding costs only $O(N^{-2})$ in gain.
In \eqref{eq:G_N(k)},
the correction to the equilibrium mean more than offsets the
factor $1-1/k$. Indeed, $1/k=3/(2N)+O(N^{-2})$ and
$g_{N,k}=O(N^{-2})$, so
\begin{equation}
 \frac{(1-1/(Ns))^2}{(1-6/N)^2}=1+\frac9N+O(N^{-2}),
 \qquad G_N(k)=4+\frac{36}{N}+O(N^{-2}).
 \label{eq:scalar-finite-jump-gain}
\end{equation}
It follows that this coalition can block at tolerance $4$ for
all sufficiently large $N$. Hence $R_N^4\leq(k-1)/N$ and
$\limsup_{N\to\infty}R_N^4\leq2/3$. The reverse bound on the
limit inferior follows from Proposition~\ref{prop:fixed-tolerance-bounds}.
Thus, under all three criteria,
\begin{equation}
 R_N^4\longrightarrow\frac23,\qquad R^4=1 .
 \label{eq:scalar-radius-limit}
\end{equation}
\end{trackingcontinuation}

\subsection[Convergence of displacements]{Convergence of profitable displacements}
\label{subsec:main-finite-displacement}

For a coalition of $k$ players, we first measure the displacement
$M^N(S,\boldsymbol\beta)$ of the expected empirical mean defined
in \eqref{eq:finite-mean-displacement}. We then compare it with the
random displacement on the same private inputs.
For a blocking convention $\mathsf X$ and a tolerance $\delta\geq0$,
define
\[
 d_{S,\mathsf X}^{N,\delta}
 :=\sup\bigl\{\|M^N(S,\boldsymbol\beta)\|_C:
    \boldsymbol\beta\in\mathcal A_S^N
    \text{ is an $\mathsf X$-block at tolerance $\delta$}\bigr\}.
\]

Suppose that $\theta_r$ lies outside the spectrum.
By Proposition~\ref{prop:finite-prescribed-impact}, for all
sufficiently large $N$ a block can produce $M$ if and only if
$F_{N,k}(M)<-\delta$. This criterion depends on $S$ only through
$k$ and is the same under all three conventions.
For $s=k/N$ we may therefore write
\[
 d_N^\delta(s):=d_{S,\mathsf X}^{N,\delta}
 =\sup\{\|M\|_C:M\in\mathcal H,\ F_{N,k}(M)<-\delta\}.
\]
Allowing any coalition of mass at most $\kappa\in[0,1]$ gives
\[
 D_N^\delta(\kappa)
 :=\max_{1\leq k\leq\lfloor N\kappa\rfloor}d_N^\delta(k/N).
\]
We take empty suprema and maxima to be zero.

The comparison between the finite and continuum displacements
requires a correction for the coalition size. In the finite game,
each member's own first variation vanishes by Nash optimality,
so only the other $k-1$ members contribute to her first-order
gain. In the continuum game, removing a single member leaves
the coalition's mass unchanged. This accounts for the factor
$1-1/k$ in the following theorem. Its effect disappears as the
coalition size grows, but persists for coalitions of fixed size,
even as the population tends to infinity.
\begin{theorem}[Convergence of profitable mean displacements]
\label{thm:finite-mean-impact}
Assume \textup{(\ref{ass:A1})}--\textup{(\ref{ass:A3})} and $\theta_r\notin\{\Lambda_n:n\geq0\}$. Set $p_r(s):=\Lambda_0-\gamma(2rs-r^2s^2)$.
Write $d(s)=d^0(s)$ and $D(\kappa)=D^0(\kappa)$ for the
corresponding continuum quantities at zero tolerance. Use the
unique finite equilibrium for all sufficiently large $N$.
\begin{enumerate}[label=\textup{(\roman*)}]
\item Fix $0<\kappa\leq1$ such that
$\min_{0\leq s\leq\kappa}p_r(s)>0$. Uniformly over $s=k/N\leq\kappa$,
\begin{equation}
 \left|d_N^0(s)-(1-1/k)d(s)\right|\leq C_\kappa s^2/N,
 \qquad D_N^0(\kappa)=D(\kappa)+O_\kappa(N^{-1}).
 \label{eq:finite-impact-margin}
\end{equation}
In particular, in \trackingcase{different},
let $K_*=\lim_{s\downarrow0}d(s)/s^2>0$ be the sharp continuum
constant in \eqref{eq:impact-constant}. For $s=k/N\downarrow0$,
\begin{equation}
 \frac{d_N^0(s)}{s^2}
       =(1-1/k)K_*+O(s+N^{-1}).
 \label{eq:finite-impact-mesoscopic}
\end{equation}
Thus, if $k\to\infty$ and $k/N\to0$, we recover the continuum
constant $K_*$. For fixed $k\geq2$ the limit is $(1-1/k)K_*$.
A single player cannot block.
\item
Fix $\kappa\in[0,1]$ and let $\delta_N\geq0$ with
$\delta_N\to0$.In \trackingcase{equal}, assume in addition that
$N^2\delta_N\to\infty$. Then
\[
 D_N^{\delta_N}(\kappa)\longrightarrow D(\kappa)
             \qquad\text{in }[0,+\infty].
\]
In particular, in \trackingcase{different} this includes
$\delta_N\equiv0$.
\item Alternatively, keep the same positive tolerance $\delta$
in both games. For a fixed mass bound $0<\kappa\leq1$ with
$\min_{0\leq s\leq\kappa}p_r(s)>0$,
\[
 D^\delta(\kappa)\leq\liminf_{N\to\infty}D_N^\delta(\kappa)
 \leq\limsup_{N\to\infty}D_N^\delta(\kappa)
 \leq\lim_{\epsilon\downarrow0}D^{\delta-\epsilon}(\kappa).
\]
Here the limit on the right uses $0<\epsilon<\delta$. Thus
$D_N^\delta(\kappa)\to D^\delta(\kappa)$ at every such $\delta$
where the continuum displacement is continuous from the left.
\end{enumerate}
\end{theorem}

\begin{trackingcontinuation}[continued, profitable displacement]
In Theorem~\ref{thm:finite-mean-impact}\textup{(iii)} we may take
$\kappa=1$ since $p_3(s)=1+(1-3s)^2\geq1$. At $\delta=4$ no
continuum coalition can block. 
Choose $k$ nearest to $2N/3$ and set $s=k/N$.
By \eqref{eq:scalar-finite-jump-gain}, the gain per member
exceeds $4$ for all sufficiently large $N$. The corresponding
optimal displacement in \eqref{eq:G_N(k)} satisfies
$M_{N,k}\to-4e/3$.
Since $\|e\|_C=1$, it follows that
\[
 D^4(1)=0,\qquad
 \liminf_{N\to\infty}D_N^4(1)\geq\frac43.
\]
For the reverse bound, Theorem~\ref{thm:finite-mean-impact}\textup{(iii)}
and \eqref{eq:scalar-continuum-displacement} give
\[
 \limsup_{N\to\infty}D_N^4(1)
 \leq\lim_{\delta\uparrow4}D^\delta(1)=\frac43.
\]
Thus $D_N^4(1)\to4/3$, even though $D^4(1)=0$. The excess
gain vanishes at rate $1/N$, while the displacement remains
bounded away from zero.
\end{trackingcontinuation}

The preceding theorem concerns the expected change in the empirical mean.
We can also measure the random change itself, coupling the original and
deviating states with the same private inputs.

\begin{corollary}[Displacement of the random empirical mean]
\label{cor:realized-impact}
Assume \textup{(\ref{ass:A1})}--\textup{(\ref{ass:A3})} and
$\theta_r\notin\{\Lambda_n:n\geq0\}$.
Fix a blocking criterion $\mathsf X$ and use the same private inputs
before and after the deviation. For $s=k/N$ and $\delta\geq0$, set
\[
 \widehat d_N^\delta(s):=
 \sup_{\substack{|S|=k,\ \boldsymbol\beta\in\mathcal A_S^N\\
 \boldsymbol\beta\text{ is an $\mathsf X$-block at tolerance $\delta$}}}
 \left(\E\|\overline X^{N,\mathrm{dev}}-\overline X^{N,*}\|_C^2\right)^{1/2},
\]
with the convention that an empty supremum is zero. Write $\widehat d_N=\widehat d_N^0$.
Fix $0<\kappa\leq1$ with $\min_{[0,\kappa]}p_r>0$.
Then for $s=k/N\leq\kappa$ and all sufficiently large $N$,
\[
 0\leq\widehat d_N^\delta(s)-d_N^\delta(s)
         \leq C_\kappa s^2/\sqrt{k},\qquad \delta\geq0.
\]
In particular, at zero tolerance, for any fixed $s_0>0$ in this range and
$k/N\to s_0$ with $k/N\leq\kappa$, $\widehat d_N(k/N)\to d(s_0)$.
Under mismatch, if $k\to\infty$ and $k/N\to0$, then
$\widehat d_N(k/N)/(k/N)^2\to K_*$ for every blocking convention.
\end{corollary}

\section[Proofs for Nash equilibria]{Proofs for finite-player Nash equilibria and their convergence}
\label{sec:proof-finite-equilibrium}

In this section, we prove the results of Section~\ref{sec:finite-tracking}.
In Subsection~\ref{subsec:proof-nash}, we characterize the Nash
equilibria of the $N$-player game by reducing the system of $N$
equations for the players' means to a single equation
(Proposition~\ref{prop:finite-tracking-equilibrium}).
In Subsection~\ref{subsec:proof-finite-convergence}, we use this
characterization to prove the convergence estimates in
Theorem~\ref{thm:finite-tracking-convergence}.

\subsection{The finite Nash equations}
\label{subsec:proof-nash}
\begin{proof}[Proof of Proposition~\ref{prop:finite-tracking-equilibrium}]
We first fix the controls of all players but one and solve the
remaining player's optimization problem. The main observation is
that the other players affect her best response only through the
means of their states. We then show that, in equilibrium, these
means coincide. This allows us to apply the characterization in
Part~I~\cite[Proposition~2.2]{CohenI} to identify all the equilibrium
means and the corresponding controls.

Fix a player $i$ and the controls of the other $N-1$ players.
For the time being, write $\mu^{N,j}=\E[X^{N,j}]$ for an arbitrary
admissible profile. At equilibrium, $X^{N,j}=X^{N,j,*}$.
Recall that $|x|_{C_t}^2:=x^{\mathsf T}C_tx$. We omit the time index
whenever there is no risk of confusion. Since the players use
their own initial states and Brownian motions, the processes
$X^{N,1},\ldots,X^{N,N}$ are independent. Hence, expanding the
square in the tracking cost, we obtain
\begin{align*}
 \E|X^{N,i}-r\overline X^N|_C^2
 &=c_N^2\E|X^{N,i}|_C^2
 -\frac{2r}{N}c_N\sum_{j\ne i}
        (\mu^{N,i})^{\mathsf T}C\mu^{N,j}
 +\frac{r^2}{N^2}\E\left|\sum_{j\ne i}X^{N,j}\right|_C^2.
\end{align*}
The last term on the right-hand side is independent of player $i$'s
control. In the second term, her control enters only through
$\mu^{N,i}$. As in Part~I~\cite[Section~4.2]{CohenI}, we write
\[
 X^{N,i}=\mu^{N,i}+Z^{N,i},
 \qquad
 \alpha^{N,i}=\bar u^{N,i}+\widetilde\alpha^{N,i},
\]
where $\bar u^{N,i}:=\E[\alpha^{N,i}]$. Both $Z^{N,i}$ and
$\widetilde\alpha^{N,i}$ have mean zero. Using the identity
\[
 \E|X^{N,i}|_C^2
 =|\mu^{N,i}|_C^2+\E|Z^{N,i}|_C^2,
\]
and its counterpart for the control, we can minimize separately
over the deterministic control $\bar u^{N,i}$ and the centered
control $\widetilde\alpha^{N,i}$. Indeed, by linearity of the state
equation, the former determines $\mu^{N,i}$ and the latter determines
$Z^{N,i}$.

\smallskip
\noindent\emph{Step 1. The mean problem.}
We compare the cost of producing a given mean path with the
corresponding cost in Part~I~\cite[(4.12)]{CohenI} when the population
mean is fixed at zero. Since player $i$ contributes to her own target, the running
state cost matrix changes from $\overline Q$ to
\[
 Q+\gamma c_N^2C=\overline Q-\varepsilon_N C.
\]
The cross term in the expansion above is linear in $\mu^{N,i}$.
Thus, up to an additive constant independent of player $i$'s control,
the least cost of producing a mean path $\mu$ is
\[
 \Phi_0(\mu)
 -\frac{\varepsilon_N}{2}\mathfrak b(\mu,\mu)
 -\omega_N\sum_{j\ne i}\mathfrak b(\mu,\mu^{N,j}),
\]
where $\Phi_0$ is defined by \eqref{eq:mean-component-cost} with
$m=0$. At a minimizer $\mu=\mu^{N,i}$ the first variation in
every direction $z\in\mathcal H$ vanishes. That is,
\[
 \mathfrak a(\mu^{N,i}-q,z)-\mathcal L_0(z)
 -\varepsilon_N\mathfrak b(\mu^{N,i},z)
 -\omega_N\sum_{j\ne i}\mathfrak b(\mu^{N,j},z)=0,
\]
which is precisely \eqref{eq:finite-tracking-mean-system}.

\smallskip
\noindent\emph{Step 2. The fluctuation problem.}
Subtracting the equation for $\mu^{N,i}$ from the state equation
gives
\[
 \dd Z_t^{N,i}
 =(A_tZ_t^{N,i}+B_t\widetilde\alpha_t^{N,i})\dd t
 +\Sigma_t\dd W_t^{N,i}.
\]
The other players do not enter the optimization over
$\widetilde\alpha^{N,i}$. The running cost matrices for the centered
state and control are $Q+\gamma c_N^2C$ and $R$, respectively,
and the terminal cost matrix is $H$. We thus obtain the Riccati
equation \eqref{eq:finite-tracking-riccati}.

\smallskip
\noindent\emph{Step 3. Strict convexity and existence of the best response.}
Recall from Steps~1 and~2 that the two problems have the same
running state cost matrix
\[
 Q+\gamma c_N^2C=\overline Q-\varepsilon_N C.
\]
Since the control and terminal costs are unchanged, replacing
$\overline Q$ by $\overline Q-\varepsilon_N C$ in the definition
of $\mathfrak a$ gives the bilinear form
\[
 \mathfrak a(y,z)
 -\varepsilon_N\int_0^T y_t^{\mathsf T}C_tz_t\dd t
 =\mathfrak a(y,z)-\varepsilon_N\mathfrak b(y,z).
\]

By the variational definition of $\Lambda_0$,
\[
 (\mathfrak a-\varepsilon_N\mathfrak b)(y,y)
 \geq\left(1-\frac{\varepsilon_N}{\Lambda_0}\right)
       \mathfrak a(y,y),
 \qquad y\in\mathcal H.
\]
It follows from \eqref{eq:finite-coercivity-condition} that this
form is coercive on $\mathcal H$. Hence the mean problem is strictly
convex and admits a unique minimizer.

We now turn to the centered control. Observe that
\eqref{eq:finite-tracking-riccati} is \eqref{eq:parameter-riccati}
with $\lambda=\varepsilon_N$. By
Proposition~\ref{prop:subcritical-forward-riccati}, it admits a
bounded symmetric solution $P^N$. Completing the square as in
\cite[proof of Proposition~2.1]{CohenI}, with running state cost
matrix $Q+\gamma c_N^2C$ and no affine terms, we obtain
\[
 \widetilde\alpha_t^{N,i,*}
 =-R_t^{-1}B_t^{\mathsf T}P_t^N
       (X_t^{N,i,*}-\mu_t^{N,i}).
\]
Under this feedback the expected deviation of the state from
$\mu^{N,i}$ solves a homogeneous linear ODE with zero initial
condition. Thus the control has mean zero, as required.

Since $Q+\gamma c_N^2C$ may be indefinite, we verify strict convexity
of the full cost with the other players' controls fixed. Let $v$ be
an admissible control variation and let $Z$ be the corresponding
state variation, i.e., $\dot Z=AZ+Bv$ and $Z_0=0$. Differentiating
$Z^{\mathsf T}P^NZ$, integrating over $[0,T]$, and using the Riccati
equation, we see that the second variation of the cost is
\[
 \E\int_0^T
 \big(v_t+R_t^{-1}B_t^{\mathsf T}P_t^NZ_t\big)^{\mathsf T}
 R_t\big(v_t+R_t^{-1}B_t^{\mathsf T}P_t^NZ_t\big)\dd t.
\]
If the last expression vanishes, the uniform positive definiteness
of $R$ implies that $\dot Z=(A-DP^N)Z$ with $Z_0=0$. Hence $Z=0$
and $v=0$. This proves strict convexity and, in particular, uniqueness
of the best response.

\smallskip
\noindent\emph{Step 4. All players have the same equilibrium mean.}
We now impose the Nash equilibrium condition. By Step~1, the
first-order condition holds simultaneously for all $N$ players.
Fix $i$ and $j$ and set $d:=\mu^{N,i}-\mu^{N,j}$. Since both means
start at $\bar x_0$, we have $d\in\mathcal H$. Subtracting the two
equations in \eqref{eq:finite-tracking-mean-system}, we obtain
\[
 \mathfrak a(d,z)-\varepsilon_N\mathfrak b(d,z)
 =-\omega_N\mathfrak b(d,z),
 \qquad z\in\mathcal H.
\]
Indeed, the terms corresponding to players other than $i$ and $j$
cancel in the two sums. Using $\varepsilon_N-\omega_N=\chi_N$ gives
\[
 \mathfrak a(d,z)-\chi_N\mathfrak b(d,z)=0,
 \qquad z\in\mathcal H.
\]
Now $N>r$ implies $c_N>0$, and hence
\[
 \chi_N\leq\chi_N(1+c_N)
 =\varepsilon_N<\Lambda_0.
\]
Taking $z=d$ and using the variational definition of $\Lambda_0$
gives
\[
 0=\mathfrak a(d,d)-\chi_N\mathfrak b(d,d)
 \geq(\Lambda_0-\chi_N)\mathfrak b(d,d).
\]
Thus $d=0$. Since $i$ and $j$ were arbitrary, all equilibrium
means coincide. Denote their common value by $m^{N,*}$.

\smallskip
\noindent\emph{Step 5. The common equilibrium mean.}
Substituting $\mu^{N,i}=m^{N,*}$ for every $i$ in
\eqref{eq:finite-tracking-mean-system} gives
\[
 \mathfrak a(m^{N,*}-q,z)
 -\bigl[\varepsilon_N+(N-1)\omega_N\bigr]
       \mathfrak b(m^{N,*},z)
 =\mathcal L_0(z).
\]
Using \eqref{eq:finite-parameter-identities} and writing
$m^{N,*}=q+y$, we obtain
\[
 \mathfrak a(y,z)-\theta_{r,N}\mathfrak b(y,z)
 =\mathcal L_{\theta_{r,N}}(z),
 \qquad z\in\mathcal H,
\]
which is \eqref{eq:finite-tracking-consensus-equation}.

We have thus obtained the consistency equation
\eqref{eq:riccati-mfg-weak-equation}, recalled from
Part~I~\cite[(2.31)]{CohenI}, with $\theta_r$
replaced by $\theta_{r,N}$. By Proposition~\ref{prop:lq-mfe}, the
common mean is uniquely determined whenever $\theta_{r,N}$ lies
outside the spectrum. At an eigenvalue, a solution exists if and
only if $\mathcal L_{\theta_{r,N}}$ vanishes on
$\mathcal E_{\theta_{r,N}}$. In this case, adding an arbitrary
element of this eigenspace to a particular solution gives all the
solutions.

\smallskip
\noindent\emph{Step 6. Recovering the equilibrium controls.}
Fix a solution $m^{N,*}$ of the equation in Step~5. By
\eqref{eq:least-control-energy}, the unique mean control of least
cost producing this path is
\[
 \bar u_t^{N,*}
 =R_t^{-1}B_t^{\mathsf T}D_t^{-1}
       (\dot m_t^{N,*}-A_tm_t^{N,*}-b_t).
\]
Adding the centered control of Step~3 yields
\eqref{eq:finite-tracking-control}. Thus every decentralized
open-loop Nash equilibrium is of this form.

Conversely, suppose that each player uses this control for a given
solution of \eqref{eq:finite-tracking-consensus-equation}. Taking
expectations in the state equations shows that each player's mean
is $m^{N,*}$. Hence all the mean equations of Step~1 hold, and the
centered controls are optimal by Step~3. By strict convexity, each
player uses her unique best response to the other players' controls.
This proves that the profile is a Nash equilibrium. In particular,
the affine representation follows from optimality among all
admissible open-loop controls.

\smallskip
\noindent\emph{Step 7. The subcase $Q\succeq0$.}
If $Q\succeq0$, the spectral shift
\eqref{eq:positive-Q-spectrum-shift} gives $\Lambda_0>\gamma$.
Since $N>r$,
\[
 \varepsilon_N=\gamma(1-c_N^2)\leq\gamma<\Lambda_0,
\]
so each player's cost is strictly convex in her control when the
other players' controls are fixed.
If also $0\leq r\leq1$, then
\[
 \theta_{r,N}=\gamma[1+(r-1)c_N]
 \leq\gamma<\Lambda_0.
\]
By Steps~5 and~6, the game admits a unique Nash equilibrium for
every $N>r$.
\end{proof}

\subsection{Convergence of the equilibrium}
\label{subsec:proof-finite-convergence}

\begin{proof}[Proof of Theorem~\ref{thm:finite-tracking-convergence}]
We split the proof into four steps. In the first two, we establish
\eqref{eq:finite-tracking-coefficient-convergence} by estimating
separately the differences between the Riccati matrices and between
the equilibrium means. In Step~3, we use these estimates to compare
the states and controls under a coupling of the two games. In
Step~4, we estimate the empirical mean and use the same coupling
to prove propagation of chaos.

Throughout the proof, $K$ denotes a generic positive constant,
independent of $N$ and $i$, that may change from line to line.

\smallskip
\noindent\emph{Step 1. Existence and convergence of the Riccati matrices.}
Recall that
\[
 c_N=1-\frac rN,
 \qquad
 \varepsilon_N=\gamma(1-c_N^2)=O(N^{-1}).
\]
Since $\Lambda_0>0$, we have $N>r$ and
$\varepsilon_N<\Lambda_0$ for all sufficiently large $N$.
Thus the finite-player Riccati equation
\eqref{eq:finite-tracking-riccati} has a bounded symmetric solution
$P^N$.

Comparing \eqref{eq:finite-tracking-riccati} and
\eqref{eq:riccati}, we see that the terminal conditions agree and
the difference between the running state cost matrices is
\[
 (Q+\gamma c_N^2C)-(Q+\gamma C)
 =-\varepsilon_N C.
\]
This difference is of order $N^{-1}$ uniformly on $[0,T]$.
Since $P$ is bounded and the right-hand side of the Riccati equation
is locally Lipschitz in its matrix argument, continuous dependence
on the coefficients yields a uniform bound on $P^N$ for all
sufficiently large $N$.

To obtain the rate of convergence, set $E^N:=P^N-P$. Subtracting
the two equations gives
\[
 -\dot E^N
 =(A-DP^N)^{\mathsf T}E^N
   +E^N(A-DP)-\varepsilon_N C,
 \qquad E_T^N=0.
\]
The coefficients of this linear equation are uniformly bounded.
Applying Gronwall's inequality backward in time, we obtain
\[
 \|P^N-P\|_{L^\infty}
 \leq K\varepsilon_N
 \leq\frac KN.
\]

\smallskip
\noindent\emph{Step 2. Existence, uniqueness, and convergence of the
equilibrium means.}
By Step~5 of the preceding proof, the effective coupling $\theta_r$
in the consistency equation of Part~I~\cite[(2.31)]{CohenI} is replaced by
\[
 \theta_{r,N}
 =\theta_r-\frac{\gamma r(r-1)}{N}
\]
in the finite game.

By assumption, $\theta_r$ lies outside the spectrum. Since the
eigenvalues tend to infinity and $\theta_{r,N}\to\theta_r$, the
distance of $\theta_{r,N}$ from the spectrum is bounded away from
zero for all sufficiently large $N$. In view of Step~1,
Proposition~\ref{prop:finite-tracking-equilibrium} yields existence
and uniqueness of the $N$-player Nash equilibrium for all such $N$.

To compare the two means, set
\[
 d^N:=m^{N,*}-m^*.
\]
Both means start at $\bar x_0$, so $d^N\in\mathcal H$.
Subtracting \eqref{eq:riccati-mfg-weak-equation} from
\eqref{eq:finite-tracking-consensus-equation} and using
\eqref{eq:affine-source} gives
\[
 \mathfrak a(d^N,z)-\theta_{r,N}\mathfrak b(d^N,z)
 =(\theta_{r,N}-\theta_r)\mathfrak b(m^*,z),
 \qquad z\in\mathcal H.
\]
Since $\theta_r$ may exceed the lowest eigenvalue, the form on
the left-hand side need not be coercive. To estimate $d^N$, we
use the $\mathfrak a$-orthonormal generalized eigenbasis
$(e_n)_{n\geq0}$ of Lemma~\ref{lem:generalized-spectrum} and write
\[
 d^N=\sum_{n\geq0}d_n^Ne_n,\qquad d_n^N:=\mathfrak a(d^N,e_n).
\]
Testing the equation for $d^N$ against $z=e_n$, we obtain
\[
 \left(1-\frac{\theta_{r,N}}{\Lambda_n}\right)d_n^N
 =(\theta_{r,N}-\theta_r)\mathfrak b(m^*,e_n).
\]
Since $\theta_r$ is not an eigenvalue and $\Lambda_n\to\infty$,
there is a constant $c>0$ such that, for all sufficiently large $N$,
\[
 \inf_{n\geq0}
 \left|1-\frac{\theta_{r,N}}{\Lambda_n}\right|\geq c.
\]
Indeed, the factors converge to one as $n\to\infty$, uniformly
for large $N$. For each of the remaining finitely many indices,
the corresponding factor converges to a nonzero limit as $N\to\infty$.

It follows from Parseval's identity that
\begin{align*}
 \|d^N\|_{\mathfrak a}^2
 &=\sum_{n\geq0}|d_n^N|^2\leq
 \frac{|\theta_{r,N}-\theta_r|^2}{c^2}
 \sum_{n\geq0}|\mathfrak b(m^*,e_n)|^2
 \leq\frac K{N^2}.
\end{align*}
For the last inequality, we used that
$z\mapsto\mathfrak b(m^*,z)$ is a bounded linear functional on
$(\mathcal H,\mathfrak a)$, so that the sum of the squares of
its coefficients is finite. By the equivalence of the
$\mathfrak a$ and $H^1$ norms, we conclude that
\[
 \|m^{N,*}-m^*\|_{H^1}\leq\frac KN.
\]
Together with Step~1, this proves
\eqref{eq:finite-tracking-coefficient-convergence}.

Notice that when $r=1$, we have $\theta_{r,N}=\theta_r$ for
every $N$. The two consistency equations are then identical,
and uniqueness gives $m^{N,*}=m^*$ exactly.

\smallskip
\noindent\emph{Step 3. Convergence of individual states and controls.}
Fix $i$ and couple the two equilibrium state processes by using
the same initial state $\zeta^{N,i}$ and Brownian motion $W^{N,i}$.
Denote by
\[
 Y_t^{N,i}:=X_t^{N,i,*}-m_t^{N,*},
 \qquad
 Y_t^i:=X_t^{i,*}-m_t^*
\]
the corresponding centered processes. From
\eqref{eq:finite-tracking-control} and \eqref{eq:resonant-control}
we obtain
\begin{align*}
 \dd Y_t^{N,i}
 &=(A_t-D_tP_t^N)Y_t^{N,i}\dd t
   +\Sigma_t\dd W_t^{N,i},\\
 \dd Y_t^i
 &=(A_t-D_tP_t)Y_t^i\dd t
   +\Sigma_t\dd W_t^{N,i},
\end{align*}
with the same initial condition
\[
 Y_0^{N,i}=Y_0^i=\zeta^{N,i}-\bar x_0.
\]
Under this coupling the stochastic integrals cancel upon
subtraction. Thus $Z^{N,i}:=Y^{N,i}-Y^i$ satisfies
\[
 \dot Z_t^{N,i}
 =(A_t-D_tP_t^N)Z_t^{N,i}
   -D_t(P_t^N-P_t)Y_t^i,
 \qquad Z_0^{N,i}=0.
\]
Applying Gronwall's inequality pathwise and then using the
Cauchy--Schwarz inequality and Step~1, we obtain
\[
 \E\sup_{t\leq T}|Z_t^{N,i}|^2
 \leq K\|P^N-P\|_{L^\infty}^2
       \E\int_0^T|Y_t^i|^2\dd t
 \leq\frac K{N^2}.
\]
In the last inequality we used the boundedness of the coefficients
in the equation for $Y^i$ and the square integrability of its
initial state. Recalling that
\[
 X^{N,i,*}-X^{i,*}
 =Z^{N,i}+(m^{N,*}-m^*),
\]
we obtain from Step~2 and the continuous embedding
$H^1(0,T;\R^d)\hookrightarrow C([0,T];\R^d)$ that
\[
 \E\sup_{t\leq T}|X_t^{N,i,*}-X_t^{i,*}|^2
 \leq\frac K{N^2}.
\]

For the controls, subtracting
\eqref{eq:resonant-control} from
\eqref{eq:finite-tracking-control} gives
\begin{align*}
 \alpha_t^{N,i,*}-\alpha_t^{i,*}
 &=-R_t^{-1}B_t^{\mathsf T}
   \bigl[P_t^NZ_t^{N,i}+(P_t^N-P_t)Y_t^i\bigr]+R_t^{-1}B_t^{\mathsf T}D_t^{-1}
       (\dot d_t^N-A_td_t^N).
\end{align*}
We use Step~1 and the estimate for $Z^{N,i}$ to bound the first
term on the right-hand side. The second term involves the derivative
of $d^N$, which explains the use of the $H^1$ norm in Step~2.
Combining the estimates gives
\begin{align*}
 \E\int_0^T|\alpha_t^{N,i,*}-\alpha_t^{i,*}|^2\dd t
 &\leq K\bigg(
 \E\sup_{t\leq T}|Z_t^{N,i}|^2
 +\|P^N-P\|_{L^\infty}^2
 +\|d^N\|_{H^1}^2\bigg)\leq\frac K{N^2}.
\end{align*}
This proves \eqref{eq:finite-tracking-player-convergence}.

\smallskip
\noindent\emph{Step 4. Convergence of the empirical mean and
propagation of chaos.}
We next estimate the difference between the empirical mean and
the mean-field equilibrium path. To this end, write
\[
 \overline X_t^{N,*}-m_t^*
 =(m_t^{N,*}-m_t^*)+\frac1N\sum_{i=1}^NY_t^{N,i}.
\]
By Step~2, the first term on the right-hand side is of order
$N^{-1}$ uniformly in time. To estimate the second term, set
\[
 \overline Y_t^N:=\frac1N\sum_{i=1}^NY_t^{N,i},
 \qquad
 \widehat W_t^N:=\frac1{\sqrt N}\sum_{i=1}^NW_t^{N,i}.
\]
Since the Brownian motions are independent, $\widehat W^N$ is a
Brownian motion. Averaging the equations for the centered processes
in Step~3, we obtain
\[
 \dd\overline Y_t^N
 =(A_t-D_tP_t^N)\overline Y_t^N\dd t
 +\frac1{\sqrt N}\Sigma_t\dd\widehat W_t^N.
\]
Similarly, independence of the initial states gives
\[
 \E|\overline Y_0^N|^2
 =\frac1N\E|\zeta-\bar x_0|^2.
\]
Thus both the initial condition and the stochastic integral are of
order $N^{-1/2}$ in root mean square. By the uniform bound on the
drift matrices and the Burkholder--Davis--Gundy and Gronwall
inequalities, we have
\[
 \E\sup_{t\leq T}|\overline Y_t^N|^2
 \leq K\left(
 \E|\overline Y_0^N|^2
 +\frac1N\int_0^T\operatorname{tr}(\Sigma_t\Sigma_t^{\mathsf T})\dd t
 \right)
 \leq\frac KN.
\]
Combining this estimate with the one in Step~2 gives
\[
 \E\sup_{t\leq T}|\overline X_t^{N,*}-m_t^*|^2
 \leq2\|m^{N,*}-m^*\|_\infty^2
     +2\E\sup_{t\leq T}|\overline Y_t^N|^2
 \leq\frac KN,
\]
which proves \eqref{eq:finite-tracking-empirical-convergence}.

Finally, the processes $X^{i,*}$ constructed in Step~3 solve the
same equation with the deterministic mean $m^*$ and independent
copies of the initial state and Brownian motion. They are therefore
independent and identically distributed.
Using the coupling of Step~3 in the definition of
$\mathcal W_{2,k}$, we obtain
\[
 \mathcal W_{2,k}^2
 \leq\sum_{i=1}^k
 \E\sup_{t\leq T}|X_t^{N,i,*}-X_t^{i,*}|^2
 \leq\frac{Kk}{N^2},
\]
which completes the proof.
\end{proof}
\begin{remark}[A sufficient finite-population threshold]
Let
\[
 d_{\theta_r}:=\operatorname{dist}
 \bigl(\theta_r,\{\Lambda_n:n\geq0\}\bigr)>0.
\]
In Theorem~\ref{thm:finite-tracking-convergence}, we may take
any integer $N_0$ strictly larger than
\begin{equation}
 \max\left\{2,r,\frac{4\gamma r}{\Lambda_0},
       \frac{2\gamma r|r-1|}{d_{\theta_r}}\right\}.
 \label{eq:explicit-N0}
\end{equation}
Indeed, for every $N\geq N_0$, we have $\varepsilon_N<\Lambda_0/2$
and the distance of $\theta_{r,N}$ from the spectrum is at least
$d_{\theta_r}/2$. The equilibrium is therefore well defined and
unique for each such $N$. Increasing the constant $K$ if necessary,
we can include the finitely many $N\geq N_0$ for which the uniform
estimates in the proof do not yet apply.
\end{remark}

\section[Proofs for coalitional robustness]{Proofs for coalitional robustness in finite-player games}
\label{sec:proof-finite-comparisons}

In this section, we prove the results of Section~\ref{sec:finite-coalitions}.
We start in Subsection~\ref{subsec:proof-pair} with the construction of
a profitable deviation by two players (Theorem~\ref{thm:finite-tracking-radius}).
In Subsection~\ref{subsec:proof-finite-prescribed}, we fix the change in
the expected empirical mean and minimize the average cost of the members
of a coalition. 

We prove the results of Subsection~\ref{subsec:main-finite-radii}
in the order in which they were stated. In
Subsection~\ref{subsec:proof-vanishing}, we study convergence to
the zero-tolerance continuum radius and identify the critical
tolerance scale. In Subsection~\ref{subsec:finite-radius-tolerance-scales},
we compare the two radii at the same tolerance.
Finally, in Subsection~\ref{subsec:finite-mean-impact}, we prove the
estimates of Subsection~\ref{subsec:main-finite-displacement} for the
changes in the expected and the realized empirical means.

\subsection[A profitable pair deviation]{A profitable deviation by two players}
\label{subsec:proof-pair}

\begin{proof}[Proof of Theorem~\ref{thm:finite-tracking-radius}]
The proof proceeds in three steps. We first identify how a change
in one player's control affects another player's tracking cost.
We then construct a deviation that uses only the player's private
information to reduce her contribution to the fluctuations of
the other player's tracking target, while leaving the expected
empirical mean unchanged. Finally, we let both players adopt this
deviation. By Nash optimality, the cost of changing one's own
control is of second order, whereas the benefit from the other
player's deviation is of first order. Consequently, both players
benefit from a sufficiently small joint deviation.

\smallskip
\noindent\emph{Step 1. The effect on the other player's cost.}
Fix two distinct players $i$ and $j$. Suppose player $j$ adds
$\varepsilon h$ to her equilibrium control, where $h$ is a
square-integrable, $\mathbb F^{N,j}$-progressively measurable
variation. Set $X^{N,j,\varepsilon}:=X^{N,j,\alpha^{N,j,*}+\varepsilon h}$
and define
the state variation by
\[
 Z_t^{N,j,h}
 :=\left.\frac{\dd}{\dd\varepsilon}
 X_t^{N,j,\varepsilon}\right|_{\varepsilon=0}.
\]
By linearity of the state dynamics,
\[
 X_t^{N,j,\varepsilon}
 =X_t^{N,j,*}+\varepsilon Z_t^{N,j,h},
 \qquad \varepsilon\in\R,
\]
where $Z^{N,j,h}$ is the unique solution of
\begin{equation}
 \dot Z_t^{N,j,h}=A_tZ_t^{N,j,h}+B_th_t,
 \qquad Z_0^{N,j,h}=0.
 \label{eq:tracking-state-variation}
\end{equation}
Since the other players keep their controls fixed, their states
remain unchanged. Hence the empirical mean changes by
$\varepsilon Z^{N,j,h}/N$. Differentiating the tracking term in
player $i$'s cost with respect to $\varepsilon$ at zero, we obtain
\begin{equation}
 D_{\alpha^{N,j}}J_r^{N,i}(\boldsymbol\alpha^{N,*})[h]
 =-\frac{\gamma r}{N}\E\int_0^T
 (X_t^{N,i,*}-r\overline X_t^{N,*})^{\mathsf T}
 C_tZ_t^{N,j,h}\dd t.
 \label{eq:tracking-cross-derivative}
\end{equation}

For each player $k$, denote the centered equilibrium state by
$Y^{N,k}:=X^{N,k,*}-m^{N,*}$. We can then write
\[
 X^{N,i,*}-r\overline X^{N,*}
 =(1-r)m^{N,*}+Y^{N,i}
   -\frac rN\sum_{k=1}^NY^{N,k}.
\]
Recall that player $j$ uses only her own initial state and Brownian
motion. Consequently, $Z^{N,j,h}$ is independent of $Y^{N,k}$ for
$k\ne j$. Since $\E Y^{N,k}=0$, it follows that
\[
 \E\mathfrak b(Y^{N,k},Z^{N,j,h})
 =\mathfrak b(\E[Y^{N,k}],\E[Z^{N,j,h}])=0,
 \qquad k\ne j.
\]
In particular, this identity holds for $k=i$ since $i\ne j$. Substituting the above
decomposition into \eqref{eq:tracking-cross-derivative}, we obtain
\begin{align}
 D_{\alpha^{N,j}}J_r^{N,i}(\boldsymbol\alpha^{N,*})[h]
 &=-\frac{\gamma r}{N}
 \left[(1-r)\mathfrak b(m^{N,*},\E[Z^{N,j,h}])
 -\frac rN\E\mathfrak b(Y^{N,j},Z^{N,j,h})\right]\notag\\
 &=\frac{\gamma r(r-1)}{N}
 \mathfrak b(m^{N,*},\E[Z^{N,j,h}])
 +\frac{\gamma r^2}{N^2}
 \E\mathfrak b(Y^{N,j},Z^{N,j,h}).
 \label{eq:tracking-conditional-residual}
\end{align}
The two terms in \eqref{eq:tracking-conditional-residual}
correspond to two distinct effects of player $j$'s deviation
on player $i$'s tracking cost. The first measures the effect
of moving the expected empirical mean, while the second
measures the effect of changing its fluctuations. 
We exploit the second effect alone. Specifically, we choose
$h$ so that $\E[Z^{N,j,h}]=0$, leaving the expected empirical
mean unchanged, and $\E\mathfrak b(Y^{N,j},Z^{N,j,h})<0$. 
The latter condition means that player $j$ moves her state
against its equilibrium fluctuations, thereby reducing, to
first order, her contribution to the variability of player
$i$'s tracking target. Thus player $j$ can lower player $i$'s
expected cost without changing the expected location of
the target.

\smallskip
\noindent\emph{Step 2. A profitable direction using private information.}
Fix a nonempty open interval $J\subset(0,T)$ and choose $a\in J$.
For $0\leq u\leq t\leq T$, let $U_N(t,u)$ solve
\[
 \partial_tU_N(t,u)=(A_t-D_tP_t^N)U_N(t,u),
 \qquad U_N(u,u)=I_d.
\] Solving the equation for the centered state and
using the independence of the initial state and the Brownian motion,
we obtain
\[
 \operatorname{Cov}(Y_a^{N,j})
 \succeq\int_0^a U_N(a,t)\Sigma_t\Sigma_t^{\mathsf T}
                 U_N(a,t)^{\mathsf T}\dd t\succ0.
\]
The final inequality follows from \textup{(\ref{ass:A4})} and the
invertibility of $U_N(a,t)$. Since $C_a\succ0$, we obtain
\[
 \E[(Y_a^{N,j})^{\mathsf T}C_aY_a^{N,j}]>0.
\]
By $L^2$-continuity of $Y^{N,j}$ and continuity of $C$, there
exists $b>a$ with $[a,b]\subset J$ such that
\[
 \E[(Y_t^{N,j})^{\mathsf T}C_tY_a^{N,j}]>0,
 \qquad t\in[a,b].
\]

Choose a smooth, nonnegative, nonzero function $\varphi$ with
compact support in $(a,b)$ and set
\[
 Z_t^{N,j}:=-\varphi(t)Y_a^{N,j}.
\]
In other words, player $j$ observes her deviation from the mean at
time $a$ and moves her state in the opposite direction over a short
time interval following $a$. By \textup{(\ref{ass:A3})}, the control
increment
\[
 h_t^{N,j}
 =R_t^{-1}B_t^{\mathsf T}D_t^{-1}
   (\dot Z_t^{N,j}-A_tZ_t^{N,j})
\]
produces this state displacement. Observe that $h^{N,j}$ is admissible.
Indeed, it vanishes up to time $a$ and thereafter depends only on
$Y_a^{N,j}$, which is square-integrable and known to player $j$ at
time $a$. Both $h^{N,j}$ and $Z^{N,j}$ vanish outside $J$.

Since $\E[Z_t^{N,j}]=0$, the first term in
\eqref{eq:tracking-conditional-residual} vanishes. Hence
\begin{align*}
 &D_{\alpha^{N,j}}J_r^{N,i}
   (\boldsymbol\alpha^{N,*})[h^{N,j}]
 =-\frac{\gamma r^2}{N^2}\int_a^b\varphi(t)
 \E[(Y_t^{N,j})^{\mathsf T}C_tY_a^{N,j}]\dd t<0.
\end{align*}
Thus player $j$ can lower player $i$'s cost to first order
without changing the expected empirical mean.

\smallskip
\noindent\emph{Step 3. The joint deviation.}
For $S=\{i,j\}$ let each member apply the rule of Step~2 to
her own state. Set $\boldsymbol\beta^\varepsilon
:=(\alpha^{N,\ell,*}+\varepsilon h^{N,\ell})_{\ell\in S}$ and
$\Delta^{N,i}(\varepsilon):=\Delta^{N,i}(\boldsymbol\beta^\varepsilon)$. Since
$\boldsymbol\alpha^{N,*}$ is a Nash equilibrium, the derivative of
player $i$'s cost with respect to her own control vanishes in the
direction $h^{N,i}$. Hence, by Step~2,
\[
 \Delta^{N,i}(\varepsilon)
 =\varepsilon
 D_{\alpha^{N,j}}J_r^{N,i}
 (\boldsymbol\alpha^{N,*})[h^{N,j}]
 +O(\varepsilon^2)<0
\]
for all sufficiently small $\varepsilon>0$. By symmetry, the
same holds for player $j$.

We have thus constructed an Aumann-strict block by any pair of
players, confined to $J$ and using only their private information.
Since a single player cannot gain by deviating from a Nash
equilibrium, the largest protected coalition size is one under
each of the three criteria. This proves \eqref{eq:finite-tracking-radii}.
\end{proof}

\subsection[Gains at a prescribed displacement]{The finite gain at a prescribed displacement}
\label{subsec:proof-finite-prescribed}

\begin{proof}[Proof of Proposition~\ref{prop:finite-prescribed-impact}]
Fix a coalition $S$ of $k$ players, write $s=k/N$, and let
$M\in\mathcal H$ be a prescribed change in the expected empirical mean.
We first decompose each control increment into its expectation and
its centered part. The key observation is that only the expectations
enter the constraint on $M$. We can therefore minimize the two
contributions to the average cost separately. We then show that the
resulting deviation gives the same gain to every member of $S$.

\smallskip
\noindent\emph{Step 1. Separate the changes in means and fluctuations.}
Let $h^{N,i}:=\beta^{N,i}-\alpha^{N,i,*}$ be player $i$'s
control increment, and let
\[
 Z_t^{N,i}:=X_t^{N,i,\beta^{N,i}}-X_t^{N,i,*}
\]
be the resulting state increment. Since both state processes
start from the same initial state and are driven by the same
Brownian motion, subtracting their dynamics gives
\[
 \dot Z_t^{N,i}=A_tZ_t^{N,i}+B_th_t^{N,i},
 \qquad Z_0^{N,i}=0.
\]
Denote $u^{N,i}=\E h^{N,i}$ and $z^{N,i}=\E Z^{N,i}$, and set
$\widetilde h^{N,i}=h^{N,i}-u^{N,i}$ and
$\widetilde Z^{N,i}=Z^{N,i}-z^{N,i}$. Taking expectations and
recalling that players outside $S$ keep their controls fixed, we obtain
\[
 \dot z^{N,i}=Az^{N,i}+Bu^{N,i},\qquad
 M=\frac1N\sum_{i\in S}z^{N,i}=s\bar z,\qquad
 \bar z:=\frac1k\sum_{i\in S}z^{N,i},
\]
where $\bar z$ is the average displacement of the members' expected
states. The centered increments of distinct players are independent
since each player uses only her own private information.

We next compute the change in the average cost of the coalition.
Since the dynamics are linear and the costs are quadratic, it suffices
to compute the first and second variations. By Nash optimality,
the first variation of each player's cost with respect to her own
control vanishes. For $i\ne j$, it follows from
\eqref{eq:tracking-cross-derivative}--\eqref{eq:tracking-conditional-residual}
that the contribution of $h^{N,j}$ to the first variation of
player $i$'s cost is
\[
 \frac{c_r}{N}\mathfrak b(m^{N,*},z^{N,j})
 +\frac{\gamma r^2}{N^2}\E\mathfrak b
 (X^{N,j,*}-m^{N,*},\widetilde Z^{N,j}).
\]
Notice that the above calculation uses only independence and is
valid also when $\Sigma$ is degenerate. For each $j\in S$, the first
term appears once in the cost of each of the $k-1$ other members.
Averaging over the coalition, we obtain
\[
 \frac{c_r}{kN}\sum_{i\in S}\sum_{j\in S\setminus\{i\}}
   \mathfrak b(m^{N,*},z^{N,j})
 =\frac{c_r(k-1)}{k}\,
   \mathfrak b\left(m^{N,*},\frac1N\sum_{j\in S}z^{N,j}\right)
 =c_r(1-1/k)\mathfrak b(m^{N,*},M).
\]

We turn to the quadratic terms. Fix $t$ and write
$|x|_{C_t}^2=x^{\mathsf T}C_tx$, suppressing the time argument in
the next display. Expanding the square and using the independence of
the centered increments to eliminate the mixed terms between distinct
players, we obtain
\begin{equation}
 \begin{aligned}
 \frac1k\sum_{i\in S}\E\left|
 Z^{N,i}-\frac rN\sum_{j\in S} Z^{N,j}\right|_C^2
 &=\frac1k\sum_{i\in S}|z^{N,i}|_C^2
   -(2rs-r^2s^2)|\bar z|_C^2\\
 &\quad+\left(1-\frac{2r-r^2s}{N}\right)
 \frac1k\sum_{i\in S}\E|\widetilde Z^{N,i}|_C^2 .
 \end{aligned}
 \label{eq:finite-coalition-mean-fluctuation-decomposition}
\end{equation}
\begin{samepage}
\begin{subequations}
For $u\in L^2(0,T;\R^p)$ and $z\in\mathcal H$, define the private energy by
\begin{equation}
 \label{eq:finite-private-energy}
 \mathcal E(u,z)
 :=\int_0^T(u_t^{\mathsf T}R_tu_t
             +z_t^{\mathsf T}\overline Q_tz_t)\,\dd t
   +z_T^{\mathsf T}Hz_T.
\end{equation}
For random increments, we evaluate $\mathcal E$ pathwise.
Since the private inputs are identically distributed, we can work
on a single player's probability space. For $h\in\mathcal A$ with $\E h=0$, let $Z^h$ solve
$\dot Z^h=AZ^h+Bh$, $Z_0^h=0$. Set $Y^N:=X^{N,i,*}-m^{N,*}$
for any fixed $i$ and define
\begin{equation}
 \begin{aligned}
 l_N(h)&:=\E\mathfrak b(Y^N,Z^h),\\
 \mathcal E_{{\rm c},N,k}(h)
 &:=\E\mathcal E(h,Z^h)
   -\frac{\gamma(2r-r^2s)}N\E\mathfrak b(Z^h,Z^h).
 \end{aligned}
 \label{eq:finite-coalition-hessian-decomposition}
\end{equation}
\end{subequations}
\end{samepage}
Combining the linear and quadratic terms and recalling that the
centered increments have zero expectation, we obtain
\begin{equation}
 \begin{aligned}
 \overline\Delta_S^N &=\Delta_{\rm det}+\Delta_{\rm c},\\
 \Delta_{\rm det} &\coloneqq\frac1{2k}\sum_{i\in S}\mathcal E(u^{N,i},z^{N,i})
 -\frac{\lambda_s}{2}\mathfrak b(\bar z,\bar z)
 +c_r(1-1/k)\mathfrak b(m^{N,*},M),\\
 \Delta_{\rm c} &\coloneqq\frac1k\sum_{i\in S}\left[
 \frac{\gamma r^2(k-1)}{N^2}l_N(\widetilde h^{N,i})
 +\frac12\mathcal E_{{\rm c},N,k}(\widetilde h^{N,i})\right].
 \end{aligned}
 \label{eq:finite-coalition-quadratic-expansion}
\end{equation}
Here $\Delta_{\rm det}$ is the average cost change when each member
adds only the mean increment $u^{N,i}=\E h^{N,i}$ to her equilibrium
control. The remaining contribution $\Delta_{\rm c}$ comes from the
centered increments $\widetilde h^{N,i}=h^{N,i}-u^{N,i}$.

\smallskip
\noindent\emph{Step 2. Minimize the cost of producing $M$.}
Recall that $\bar z=M/s$. For fixed $M$, only the sum of the private energies in
$\Delta_{\rm det}$ depends on the individual mean increments.
By \eqref{eq:least-control-energy} and Jensen's inequality,
\[
 \frac1k\sum_{i\in S}\mathcal E(u^{N,i},z^{N,i})
 \geq\frac1k\sum_{i\in S}\mathfrak a(z^{N,i},z^{N,i})
 \geq\mathfrak a(\bar z,\bar z)=\frac{\mathfrak a(M,M)}{s^2}.
\]
We attain equality in both inequalities by assigning to each
member the same deterministic control increment of least energy
that produces $M/s$. This gives the first two terms in
\eqref{eq:finite-impact-expansion}. Notice that since $M$ is fixed,
the argument applies regardless of the sign of $\Lambda_0-\lambda_s$.

\smallskip
\noindent\emph{Step 3. Optimize the fluctuations.}
It remains to minimize $\Delta_{\rm c}$ in
\eqref{eq:finite-coalition-quadratic-expansion}. Each of its summands
depends only on one player's centered increment, and the minimization
problem is the same for all players. By \eqref{eq:tracking-state-variation},
$\E\sup_{t\leq T}|Z_t^h|^2\leq C\|h\|_{\mathcal A}^2$.
Combining this estimate with the uniform second moment bound for
$Y^N$ obtained from \eqref{eq:finite-tracking-player-convergence}
and applying the Cauchy--Schwarz inequality, we get
\begin{equation}
 \left|\frac{\gamma r^2(k-1)}{N^2}l_N(h)\right|
 \leq \frac{C(k-1)}{N^2}\|h\|_{\mathcal A}.
 \label{eq:finite-coalition-linear-bound}
\end{equation}
By \textup{(\ref{ass:A2})}, $\E\mathcal E(h,Z^h)\geq r_0\|h\|_{\mathcal A}^2$. The correction in
\eqref{eq:finite-coalition-hessian-decomposition} is bounded in
absolute value by $C\|h\|_{\mathcal A}^2/N$ for all $k\leq N$.
Hence, for all sufficiently large $N$,
\begin{equation}
 \mathcal E_{{\rm c},N,k}(h)
 \geq (r_0-C/N)\|h\|_{\mathcal A}^2
 \geq \tfrac12 r_0\|h\|_{\mathcal A}^2.
 \label{eq:finite-coalition-hessian-bound}
\end{equation}
It follows that the functional in brackets in
\eqref{eq:finite-coalition-quadratic-expansion} is strictly convex
and coercive on the closed subspace of centered controls. Thus its minimum is attained, and we set
\begin{align}\label{eq:gnk}
 -g_{N,k}:=\min_{\substack{h\in\mathcal A\\ \E h=0}}
 \left\{\frac{\gamma r^2(k-1)}{N^2}l_N(h)
       +\tfrac12\mathcal E_{{\rm c},N,k}(h)\right\}.
\end{align} The upper bound below follows by taking
$h=0$. For the lower bound, we use the last two estimates and
complete the square in $\|h\|_{\mathcal A}$ to obtain
\[
 0\geq -g_{N,k}\geq
 \inf_{x\geq0}\left\{\frac{r_0}{4}x^2-\frac{C(k-1)}{N^2}x\right\}
 =-\frac{C^2(k-1)^2}{r_0 N^4}.
\]
This proves \eqref{eq:finite-impact-noise}. We now let each member
apply the unique minimizing rule to her own private inputs and add
the deterministic increment from Step~2. Since the minimizing rule
is centered, the displacement of the expected empirical mean is
still $M$. By symmetry, each member's cost changes by $F_{N,k}(M)$.
Consequently, if $F_{N,k}(M)<-\delta$, this deviation satisfies all
three blocking criteria. Otherwise, no deviation inducing $M$ can
satisfy even the aggregate criterion.
\end{proof}

\subsection[Radii at vanishing tolerances]{Radius convergence at vanishing tolerances}
\label{subsec:proof-vanishing}

In Subsection~\ref{subsubsec:proof-recovery}, we prove
Theorem~\ref{thm:detectable-radius-convergence}, which gives
conditions under which the finite radii converge to $R_*$.
In Subsection~\ref{subsubsec:proof-noise-scale}, we show why
the rate at which the tolerance vanishes matters in
\trackingcase{equal} by proving Proposition~\ref{prop:finite-noise-scale}.

\subsubsection{Recovery of the continuum radius}
\label{subsubsec:proof-recovery}

\begin{proof}[Proof of Theorem~\ref{thm:detectable-radius-convergence}]
In \trackingcase{none}, Corollary~\ref{cor:finite-tracking-decoupled}
gives $\cR_{\mathsf X,N}^{\delta_N}=1=R_*$ for every $N$ and every
blocking criterion $\mathsf X$. We therefore assume that $r>0$.
The proof proceeds in three steps. We first compute the cost of
a common deterministic perturbation of the equilibrium controls.
We then combine this calculation with Corollary~\ref{cor:finite-subcritical-gain}
to determine the largest protected coalition size when $R_*>0$.
Finally, when $R_*=0$, we construct profitable deviations confined to
a prescribed time interval for coalitions of arbitrarily small
positive mass.

\smallskip
\noindent\emph{Step 1. The cost change under a common deterministic increment.}
Fix $N$ sufficiently large that the finite Nash equilibrium is unique,
as guaranteed by Theorem~\ref{thm:finite-tracking-convergence}.
Let $S$ have $k$ members and put $s=k/N$. For $z\in\mathcal H$, let
\[
 u_t^z=R_t^{-1}B_t^{\mathsf T}D_t^{-1}(\dot z_t-A_tz_t)
\]
be the least-energy control producing $z$, as in
\eqref{eq:least-control-energy}. Each member adds $\varepsilon u^z$
to her equilibrium control, while outsiders keep their controls fixed.
By linearity of the dynamics, each member's state changes by
$\varepsilon z$ and the empirical mean changes by $s\varepsilon z$.
Thus each member's tracking residual changes by
$(1-rs)\varepsilon z$.

Fix $i\in S$ and write
$\beta^{N,j,\varepsilon}=\alpha^{N,j,*}+\varepsilon u^z$
for every $j\in S$ and
$\boldsymbol\beta^\varepsilon:=(\beta^{N,j,\varepsilon})_{j\in S}$.
Since the equilibrium is symmetric and all members use the same
increment, each member's cost change equals the average,
\[
 \Delta^{N,i}(\varepsilon):=\Delta^{N,i}(\boldsymbol\beta^\varepsilon)
 =\overline\Delta_S^N(\boldsymbol\beta^\varepsilon).
\]
The increment is deterministic, so $\Delta_{\rm c}=0$ in
\eqref{eq:finite-coalition-quadratic-expansion}. Moreover,
\[
 \bar z=\varepsilon z,\qquad M=s\varepsilon z,\qquad
 \mathcal E(\varepsilon u^z,\varepsilon z)
 =\varepsilon^2\mathfrak a(z,z),
\]
where the last equality follows from \eqref{eq:energy-form-diagonal-interpretation}.
Substituting into $\Delta_{\rm det}$ and using
$c_r(1-1/k)s=-\gamma r(1-r)(k-1)/N$, we obtain, for every
$\varepsilon\in\R$ and $i\in S$,
\begin{equation}
 \begin{aligned}
 \Delta^{N,i}(\varepsilon)
 &=-\varepsilon\gamma r(1-r)\frac{k-1}{N}
      \mathfrak b(m^{N,*},z)\\
 &\quad+\frac{\varepsilon^2}{2}
   \left[\mathfrak a(z,z)
   -\gamma(2rs-r^2s^2)\mathfrak b(z,z)\right].
 \end{aligned}
 \label{eq:detectable-common-increment}
\end{equation}

\smallskip
\noindent\emph{Step 2. The positive radius in \trackingcase{equal}.}
Here $R_*=\cR_r^*>0$. By Corollary~\ref{cor:finite-subcritical-gain},
every deviation by a coalition of fraction $s\leq R_*$ satisfies
\[
 \overline\Delta_S^N\geq-\frac{C}{N^2}>-\delta_N
\]
for all sufficiently large $N$. The second inequality is the only
place in the proof where we use \eqref{eq:detectable-tolerance-scale}.
It rules out an aggregate block and, a fortiori, a block under either
of the other two criteria. Since $k/N\leq R_*$ is equivalent to
$k\leq\lfloor NR_*\rfloor$, no coalition of at most
$\lfloor NR_*\rfloor$ players can block. Since
$K_{\mathsf X,N}^{\delta_N}$ is the largest integer with this
property, it follows from \eqref{eq:finite-tracking-radius-definitions}
that
\[
 K_{\mathsf X,N}^{\delta_N}\geq\lfloor NR_*\rfloor
 \qquad\text{for every }\mathsf X.
\]
If $R_*=1$, equality follows immediately.

Suppose now that $0<R_*<1$. To establish the reverse inequality,
it suffices to exhibit a block by a coalition $S$ of size
$k_N=\lfloor NR_*\rfloor+1$. Denote $s_N=k_N/N$.
By \eqref{eq:finite-matched-mean}, the linear term in
\eqref{eq:detectable-common-increment} vanishes for all sufficiently
large $N$. Choose a lowest generalized eigenfunction $z$, so that
$\mathfrak a(z,z)=\Lambda_0\mathfrak b(z,z)$. Then
\[
 \Delta^{N,i}(\varepsilon)
 =\frac{\varepsilon^2}{2}p_r(s_N)\mathfrak b(z,z),
 \qquad i\in S.
\]
By \eqref{eq:tracking-critical-radius} and
\eqref{eq:tracking-radius-polynomial}, $R_*<1$ implies that
$R_*$ is the smaller of the two distinct roots of $p_r$.
Since $0<s_N-R_*\leq1/N$, we have $p_r(s_N)<0$ for all
sufficiently large $N$. For each such $N$, choose $\varepsilon$ with
\[
 \varepsilon^2>
 \frac{2\delta_N}{-p_r(s_N)\mathfrak b(z,z)}.
\]
Observe that $\varepsilon$ may depend on $N$. Indeed, $p_r(s_N)$
tends to zero, and every finite multiple of $u^z$ is admissible.
With this choice of $\varepsilon$, each member gains strictly more
than $\delta_N$.
Thus, a coalition of size $k_N$ can block under all
three criteria. By the definition of $K_{\mathsf X,N}^{\delta_N}$,
we therefore have
\[
 K_{\mathsf X,N}^{\delta_N}\leq k_N-1=\lfloor NR_*\rfloor.
\]
Together with the lower bound established above, this gives
$K_{\mathsf X,N}^{\delta_N}=\lfloor NR_*\rfloor$.
Recalling \eqref{eq:finite-tracking-radius-definitions}, we obtain
\[
 0\leq R_*-\cR_{\mathsf X,N}^{\delta_N}
=\frac{NR_*-\lfloor NR_*\rfloor}{N}
 <\frac1N,
\]
which gives \eqref{eq:detectable-radius-grid-rate} and convergence
in every positive-radius case.

\smallskip
\noindent\emph{Step 3. The zero radius in \trackingcase{different}.}
Here $R_*=0$ by Theorem~\ref{thm:lq-radius}.
Fix any open interval $J\subset(0,T)$ on which $m^*$ is not
identically zero. Choose $t_0\in J$ with $m_{t_0}^*\ne0$ and a
nonnegative $\varphi\in C_c^\infty(J)$ with $\varphi(t_0)>0$.
Set $z_t=\varphi(t)m_t^*$. Then $z\in\mathcal H$ and, by continuity
of $m^*$ and \textup{(\ref{ass:A2})},
\[
 \mathfrak b(m^*,z)
 =\int_J\varphi(t)(m_t^*)^{\mathsf T}C_tm_t^*\,\dd t>0.
\]
Since $z$ has compact support in $J$, both $z$ and its weak
derivative vanish almost everywhere outside $J$. By the expression
for $u^z$ in Step~1, the members' controls thus remain unchanged
almost everywhere outside $J$. Their states agree pathwise with
their equilibrium states there by continuity of $z$.

Fix $s\in(0,1)$ and let $S$ have $k_N=\lfloor Ns\rfloor$ members,
so that $k_N\geq2$ for all sufficiently large $N$. Write $s_N=k_N/N$.
By \eqref{eq:finite-tracking-coefficient-convergence},
$m^{N,*}\to m^*$ in $H^1$. Since both $(k_N-1)/N$ and $s_N$ tend
to $s$, the common cost change in \eqref{eq:detectable-common-increment}
converges for each fixed $\varepsilon$ to
\[
 -\varepsilon\gamma r(1-r)s\,\mathfrak b(m^*,z)
 +\frac{\varepsilon^2}{2}
  \left[\mathfrak a(z,z)
  -\gamma(2rs-r^2s^2)\mathfrak b(z,z)\right].
\]
Since $r>0$, $r\ne1$, and $\mathfrak b(m^*,z)>0$, the coefficient
of $\varepsilon$ is nonzero. We can therefore fix $\varepsilon$
with the same sign as $1-r$ and sufficiently small absolute value
so that the last display is strictly negative. Since $\delta_N\to0$, for all sufficiently large $N$ the common gain satisfies
\[
 -\Delta^{N,i}(\varepsilon)>\delta_N
 \qquad\text{for every }i\in S.
\]
Thus, even with the restriction to $J$, a coalition of $k_N$
players can block under all three criteria. In particular, the
largest protected fraction is at most $(k_N-1)/N<s$, with or
without this restriction. Letting $s\downarrow0$ proves the
desired convergence in both cases, including when $\delta_N\equiv0$.
\end{proof}

\begin{remark}[Deviations confined to a subinterval]
In \trackingcase{different}, the construction in Step~3 gives a
first-order gain on any open interval $J\subset(0,T)$ on which
the target differs from the mean at some time. In
\trackingcase{equal}, the first variation vanishes for every
deterministic perturbation. The critical mass then depends on the
least cost of a displacement over the entire horizon, as discussed
in \cite[Remark~5.1]{CohenI}.

Requiring the controls and the states to remain unchanged outside
$J$ preserves the lower bound in Step~2. For the reverse inequality,
however, we used a lowest eigenfunction. This eigenfunction need
not vanish outside $J$, and the infimum of the Rayleigh quotient
may increase when we restrict it to paths vanishing outside $J$.
Thus the argument for the rounding formula need not apply under
this restriction.
\end{remark}

\subsubsection{The critical tolerance scale under private noise}
\label{subsubsec:proof-noise-scale}
In \trackingcase{equal}, the bound $G_N(k)\leq C/N^2$ for
$k/N\leq R_*$ sufficed to prove Theorem~\ref{thm:detectable-radius-convergence}
when $N^2\delta_N\to\infty$. To determine the limiting radius
when $N^2\delta_N$ has a finite limit, we need the leading term
of $G_N(k)=g_{N,k}$ uniformly over the same range of coalition sizes.

\begin{proof}[Proof of Proposition~\ref{prop:finite-noise-scale}]
We first identify the coefficient $c_{\rm noise}$ and show that it
is strictly positive. We then derive an asymptotic expansion for
$g_{N,k}$, uniform in $k$, and use it to compare the maximal gain
with the prescribed tolerance.

Let $Y=X^{i,*}-m^*$ denote the centered equilibrium state of a
continuum player. Given a centered control increment $h$ adapted
to her private filtration, let $Z^h$ solve
$\dot Z^h=AZ^h+Bh$, $Z_0^h=0$. Recall the definition of
$\mathcal E$ in \eqref{eq:finite-private-energy}.
Set $\mathcal E_{\rm c}(h)=\E\mathcal E(h,Z^h)$ and
$l(h)=\E\mathfrak b(Y,Z^h)$, and define
\begin{equation}
 c_{\rm noise}:=\frac{\gamma^2r^4}{2}
       \sup_{\substack{h\in\mathcal A\setminus\{0\}\\\E h=0}}
          \frac{l(h)^2}{\mathcal E_{\rm c}(h)}.
 \label{eq:noise-constant}
\end{equation}
The constant is finite since $\mathcal E_{\rm c}(h)\geq c\|h\|_{\mathcal A}^2$
and $l$ is bounded. To see that it is strictly positive, we argue
as in Step~2 of the proof of Theorem~\ref{thm:finite-tracking-radius}.
Fix $0<t_0<T$. By \textup{(\ref{ass:A4})},
$\E[Y_{t_0}^{\mathsf T}C_{t_0}Y_{t_0}]>0$. Hence, by continuity,
$\E[Y_t^{\mathsf T}C_tY_{t_0}]>0$ on a short interval to the right
of $t_0$. Choose a nonnegative smooth function $\varphi$, not
identically zero, with compact support in that interval. By
\textup{(\ref{ass:A3})} and \eqref{eq:least-control-energy}, there
exists a centered control increment $h$ that produces
$Z_t^h=\varphi(t)Y_{t_0}$. For this choice of $h$ we have $l(h)>0$.

Recall $l_N$ and $\mathcal E_{{\rm c},N,k}$ from
\eqref{eq:finite-coalition-hessian-decomposition}, with $s=k/N$.
We couple the finite and continuum players using the same initial
state and Brownian motion. For each nonzero centered $h\in\mathcal A$, we minimize
the expression in brackets in
\eqref{eq:finite-coalition-quadratic-expansion} over increments
of the form $th$, $t\in\R$. Taking the infimum over all such
directions $h$, and recalling the definition of $g_{N,k}$ in \eqref{eq:gnk}, we obtain
\[
 N^2g_{N,k}=\left(\frac{k-1}{N}\right)^2
 \frac{\gamma^2r^4}{2}
 \sup_{\substack{h\in\mathcal A\setminus\{0\}\\\E h=0}}
 \frac{l_N(h)^2}{\mathcal E_{{\rm c},N,k}(h)}
 =\left(\frac{k-1}{N}\right)^2
       [c_{\rm noise}+O(N^{-1})].
\]
To justify the last equality,
observe that $l_N$ is linear, while
$\mathcal E_{{\rm c},N,k}$ and $\mathcal E_{\rm c}$ are quadratic.
Hence the quotient is unchanged when we replace $h$ by
$h/\sqrt{\mathcal E_{\rm c}(h)}$. We may therefore restrict
the supremum to $\mathcal E_{\rm c}(h)=1$, in which case
$\|h\|_{\mathcal A}\leq r_0^{-1/2}$ by \textup{(\ref{ass:A2})}.
For these $h$, the bound
on the state increment gives
$\mathcal E_{{\rm c},N,k}(h)=1+O(N^{-1})$, uniformly in $k$ and $h$.
By \eqref{eq:finite-tracking-player-convergence}, we also have
$l_N(h)=l(h)+O(N^{-1})$ uniformly over the same set.

For $s=k/N\leq R_*$, Corollary~\ref{cor:finite-subcritical-gain}
gives $G_N(k)=g_{N,k}$. Consequently, $N^2g_{N,k}$ converges to
$c_{\rm noise}s^2$ uniformly over these grid points. Since
$N^2\delta_N\to a$, every mass bound strictly below both $R_*$
and $\sqrt{a/c_{\rm noise}}$ is eventually protected.

For the reverse inequality, suppose first that
$\sqrt{a/c_{\rm noise}}<R_*$. For any $s$ strictly between these
two values, coalitions with $\lfloor Ns\rfloor$ players can block
for all sufficiently large $N$. Letting $s$ decrease to
$\sqrt{a/c_{\rm noise}}$ gives the desired upper bound.
If $R_*<1$ and $R_*\leq\sqrt{a/c_{\rm noise}}$, the first grid point
above $R_*$ admits a deviation with arbitrarily large gains for
all sufficiently large $N$, as shown in Step~2 of the proof of
Theorem~\ref{thm:detectable-radius-convergence}. For $R_*=1$, the
upper bound of one is immediate. This proves the result also for
$a=0$ and $a=+\infty$.
\end{proof}

\begin{example}[The tolerance scale in a scalar game]
\label{ex:noise-scale}
Take $T=1$, $A=b=H=f=h=0$, $B=R=C=\Sigma=\gamma=r=1$,
$Q=-1$, and $\zeta=0$. Then $\overline Q=0$, $P=0$, and $Y=W$.
By \cite[Example~3.1, (3.12)]{CohenI}, $\Lambda_0=\pi^2/4>1$,
so $R_*=1$. For a centered control increment $u$,
$Z_t^u=\int_0^t u_v\dd v$. Fubini's theorem and
$\E[W_t\mid\mathcal F_v]=W_v$ for $v\leq t$ yield
\[
 l(u)=\E\int_0^1 W_t\int_0^t u_v\dd v\dd t
     =\E\int_0^1(1-v)W_vu_v\dd v.
\]
Since $\mathcal E_{\rm c}(u)=\E\int_0^1u_v^2\dd v$, equality in
the Cauchy--Schwarz inequality is attained for $u_v=(1-v)W_v$.
Substituting this choice in \eqref{eq:noise-constant} yields
\[
 c_{\rm noise}=\frac12\int_0^1v(1-v)^2\dd v=\frac1{24}.
\]
At tolerance $\delta_N=a/N^2$ the limiting radius is
$\min\{1,\sqrt{24a}\}$. For example, $a=1/96$ recovers half
of the continuum radius.
\end{example}

\subsection{Comparisons at a common gain tolerance}
\label{subsec:finite-radius-tolerance-scales}
We now impose the same tolerance in both games.
In Subsection~\ref{subsubsec:proof-common-tolerance}, we prove
Theorem~\ref{thm:finite-same-tolerance}, including the uniform
error bound for small tolerances in \trackingcase{different}.
In Subsection~\ref{subsubsec:proof-fixed-tolerance}, we prove
Proposition~\ref{prop:fixed-tolerance-bounds} for an arbitrary
fixed $\delta>0$, allowing the continuum radius to jump at $\delta$.

\subsubsection{Uniform estimates for small tolerances}
\label{subsubsec:proof-common-tolerance}

\begin{proof}[Proof of Theorem~\ref{thm:finite-same-tolerance}]
We first prove part~\textup{(i)}. In \trackingcase{none}, both radii equal
one at every tolerance by Theorem~\ref{thm:lq-radius} and
Corollary~\ref{cor:finite-tracking-decoupled}. In
\trackingcase{equal}, Theorem~\ref{thm:lq-radius} gives
$R^\delta=R_*$ for every $\delta\geq0$. For $\delta_N\to0$
with $N^2\delta_N\to\infty$, the claimed identity therefore
follows directly from \eqref{eq:detectable-radius-grid-rate}.

For a fixed $\delta>0$, we use the two bounds from Step~2 of
the proof of Theorem~\ref{thm:detectable-radius-convergence}.
By Corollary~\ref{cor:finite-subcritical-gain}, every coalition
of mass at most $R_*$ has maximal average gain at most
$C/N^2<\delta$ for all sufficiently large $N$. If $R_*=1$,
this proves the claim. If $R_*<1$, the deviation along a lowest
eigenfunction constructed in that step gives each member of a
coalition of size $\lfloor NR_*\rfloor+1$ an arbitrarily large
gain. Thus $R_N^\delta=\lfloor NR^\delta\rfloor/N$ in either case.

We turn to part~\textup{(ii)}. In \trackingcase{different},
by \eqref{eq:continuum-small-coalition-gain},
$G(s)\sim G_*s^2$ as $s\downarrow0$. We compare the square
roots of the gains because $\sqrt{G(s)}$ grows at least linearly
near zero. This will turn a uniform $O(N^{-1})$ bound on the
difference between the square roots into a bound of the same
order on the difference between the radii.

Choose
$0<\sigma<\min\{1,1/r\}$ with $\lambda_\sigma<\Lambda_0$
as in Theorem~\ref{thm:continuum-tolerance-radius}.
Recall that $\mathfrak q_s=\mathfrak a-\lambda_s\mathfrak b$. 
To compare the finite and continuum gains, it is convenient
to separate the dependence on the coalition mass from that
on the equilibrium mean. For $s\in[0,\sigma]$ and a mean
path $m$, put
\[
 L_s(m):=\frac{|c_r|}{\sqrt{2}}
     \sup_{z\ne0,\, z\in\mathcal H}\frac{|\mathfrak b(m,z)|}
                         {\sqrt{\mathfrak q_s(z,z)}} .
\]
This quantity measures the largest first-order benefit of
moving the mean relative to the square root of the associated
quadratic cost. In particular, by
\eqref{eq:continuum-tolerance-gain-profile},
\[
 G(s)=s^2L_s(m^*)^2,
 \qquad L_0(m^*)=\sqrt{G_*}.
\]
Thus $\sqrt{G(s)}=sL_s(m^*)$ on $[0,\sigma]$, including at $s=0$.
Since $\lambda_s$ is increasing on $[0,\sigma]$, the denominator
in the definition of $L_s$ is decreasing in $s$. Hence
$L_s(m^*)$ is nondecreasing and $L_0(m^*)=\sqrt{G_*}>0$.
It follows that
\begin{equation}
\sqrt{G(t)}-\sqrt{G(s)}\geq (t-s)L_s(m^*)\geq\sqrt{G_*}(t-s),
 \qquad 0\leq s\leq t\leq\sigma .
 \label{eq:gain-profile-inverse-bound}
\end{equation}

For $s=k/N\leq\sigma$, optimizing \eqref{eq:finite-impact-expansion}
along each direction, as in \eqref{eq:continuum-tolerance-gain-profile},
we obtain
\[
 G_N(k)=(s-1/N)^2L_s(m^{N,*})^2+g_{N,k}.
\]
The forms $\mathfrak q_s$
are uniformly coercive for $s\in[0,\sigma]$.
Thus $F_{N,k}$ has a unique minimizer. By
Proposition~\ref{prop:finite-prescribed-impact}, a joint deviation
at this displacement gives every member the gain $G_N(k)$.
By the same coercivity bound, the
Cauchy--Schwarz inequality, and $\|m^{N,*}-m^*\|_{H^1}=O(1/N)$,
we have $|L_s(m^{N,*})-L_s(m^*)|\leq C/N$. Also,
$\sqrt{g_{N,k}}\leq C(k-1)/N^2$ by \eqref{eq:finite-impact-noise}.
Combining these estimates gives, uniformly over $k/N\leq\sigma$,
\[
 \bigl|\sqrt{G_N(k)}-\sqrt{G(k/N)}\bigr|\leq C_1/N .
\]

Fix $0<\delta_0<G(\sigma/2)$. For $0\leq\delta\leq\delta_0$,
put $t=R^\delta$. By Theorem~\ref{thm:continuum-tolerance-radius},
$\sqrt{G(t)}=\sqrt{\delta}$ and $0\leq t<\sigma/2$ for $\delta>0$.
The same holds at $\delta=0$ since $R^0=G(0)=0$.
Choose $a>C_1/\sqrt{G_*}$. By \eqref{eq:gain-profile-inverse-bound}
and the last display, $\sqrt{G_N(k)}<\sqrt\delta$ for $k/N<t-a/N$.
Likewise, $\sqrt{G_N(k)}>\sqrt\delta$ for $t+a/N<k/N\leq\sigma$.
For large $N$, the first grid point above $t+a/N$ belongs to this
interval. Taking into account the grid spacing, we conclude that
$R_N^\delta$ lies within $(a+2)/N$ of $t$, also when $t<a/N$.
This proves \eqref{eq:same-tolerance-grid-error}. Notice that the
argument does not require monotonicity of the finite gains in $k$.

For any nonnegative sequence $\delta_N\to0$, we eventually have
$\delta_N\leq\delta_0$. Thus the absolute error is at most $C/N$.
Since $R^0=0$ and \eqref{eq:continuum-tolerance-radius} gives
$R^\delta\to0$ as $\delta\downarrow0$, both radii converge to zero.

It remains to estimate the relative error. For any positive sequence
$\delta_N\to0$, we have $R^{\delta_N}\sim\sqrt{\delta_N/G_*}$ by
\eqref{eq:continuum-tolerance-radius}. Dividing
\eqref{eq:same-tolerance-grid-error} by $R^{\delta_N}$, we obtain,
for all sufficiently large $N$,
\[
 \left|\frac{R_N^{\delta_N}}{R^{\delta_N}}-1\right|
 \leq \frac{C}{N R^{\delta_N}}
 \leq \frac{2C\sqrt{G_*}}{N\sqrt{\delta_N}}.
\]
The last expression tends to zero if $N^2\delta_N\to\infty$.
This is the only place in the proof of part~\textup{(ii)} where
we use this additional assumption.
\end{proof}

\subsubsection{An arbitrary fixed positive tolerance}
\label{subsubsec:proof-fixed-tolerance}

\begin{proof}[Proof of Proposition~\ref{prop:fixed-tolerance-bounds}]
We start with the lower bound on the radii. Here we need to
control the gains of all coalitions up to a given mass, uniformly
in the coalition size. For the upper bound it suffices to consider
one profitable deviation at a time.

Recall that $G(s)=\sup_M[-F_s(M)]$ is the maximal average gain
in the continuum game and that $G_N(k)$ is its finite counterpart
at $s=k/N$. To compare these gains, recall from
\eqref{eq:impact-at-mean} and \eqref{eq:finite-impact-expansion}
that
\begin{align*}
 F_s(M)
 &=\frac{\mathfrak q_s(M,M)}{2s^2}
   +c_r\mathfrak b(m^*,M),\\
 F_{N,k}(M)
 &=\frac{\mathfrak q_s(M,M)}{2s^2}
   +c_r\left(1-\frac1k\right)\mathfrak b(m^{N,*},M)
   -g_{N,k},
\end{align*}
where $\mathfrak q_s:=\mathfrak a-\lambda_s\mathfrak b$.
Thus the two cost functions have the same quadratic term and
differ only in their linear and constant terms.

In the proof of part~\textup{(ii)} of
Theorem~\ref{thm:finite-same-tolerance}, we restricted attention
to sufficiently small coalition masses,
for which $\mathfrak q_s$ is uniformly coercive. Here the
tolerance is arbitrary, and we must also consider larger
coalitions. In particular, when $\lambda_s=\Lambda_0$,
the quadratic form is nonnegative but vanishes along the
lowest eigenspace. Along these directions, even an arbitrarily
small nonzero linear term would lead to an unbounded gain.
Consequently, the convergence $m^{N,*}\to m^*$ alone does
not suffice to compare the maximal gains.

We therefore exploit the spectral representation of the
equilibrium means to compare the linear terms in each
eigendirection. This will allow us to control the finite
gain uniformly in the coalition size, even when
$\mathfrak q_s$ has a nontrivial kernel. To this end, we use the eigenbasis
introduced in Section~\ref{sec:benchmark}. Subtracting the two mean
equations \eqref{eq:finite-tracking-consensus-equation} and
\eqref{eq:riccati-mfg-weak-equation} and testing against an
$\mathfrak a$-orthonormal eigenfunction $e_n$, we obtain, since
$m^{N,*}-m^*\in\mathcal H$,
\[
 \mathfrak b(m^{N,*},e_n)=t_{n,N}\mathfrak b(m^*,e_n),
 \qquad
 t_{n,N}=\frac{\Lambda_n-\theta_r}{\Lambda_n-\theta_{r,N}}.
\]
Since $\theta_r$ lies outside the spectrum, $\Lambda_n\to\infty$,
and $\theta_{r,N}=\theta_r+O(1/N)$, the denominators are bounded
away from zero uniformly in $n$ for all sufficiently large $N$.
In particular, $|t_{n,N}|\leq L_N:=1+C/N$. We can thus define
a bounded linear operator $T_N$ on $\mathcal H$ by
$T_Ne_n=t_{n,N}e_n$. Expanding $M\in\mathcal H$ in the eigenbasis
and using continuity, we get
$\mathfrak b(m^{N,*},M)=\mathfrak b(m^*,T_NM)$.

Suppose that $G(s)<\infty$. Then $\mathfrak q_s$ is nonnegative,
since otherwise a coalition could obtain arbitrarily large gains
by scaling a displacement in a negative direction. The diagonal
entries of $\mathfrak q_s$ in the eigenbasis are
$1-\lambda_s/\Lambda_n$. Hence
$\mathfrak q_s(T_NM,T_NM)\leq L_N^2\mathfrak q_s(M,M)$,
even if some of these entries vanish. Taking
$M'=(1-1/k)T_NM/L_N^2$ in the continuum cost formula makes the
linear terms of $L_N^2F_s(M')$ and $F_{N,k}(M)$ coincide. Comparing
the quadratic terms by the preceding inequality, we deduce from
\eqref{eq:finite-impact-expansion} that
$-F_{N,k}(M)\leq-L_N^2F_s(M')+g_{N,k}$. Taking suprema over $M$
and using \eqref{eq:finite-impact-noise}, we obtain
\[
 G_N(k)\leq L_N^2 G(k/N)+C/N^2.
\]
This inequality is immediate if $G(k/N)=+\infty$.
Fix $0<\epsilon<\delta$. The last estimate implies that, for all
sufficiently large $N$, $G_N(k)\leq\delta$ whenever
$G(k/N)\leq\delta-\epsilon$. In particular, for each
$\kappa<R^{\delta-\epsilon}$, every coalition of size at most
$\lfloor N\kappa\rfloor$ is eventually protected. Letting
$\kappa\uparrow R^{\delta-\epsilon}$ and then
$\epsilon\downarrow0$ gives the lower bound.

For the upper bound, it suffices to show that every continuum
block can be reproduced in a sufficiently large finite game.
Fix a continuum coalition of mass $s>0$ and a displacement
$M\in\mathcal H$ such that $F_s(M)<-\delta$. Set
$k_N=\lfloor Ns\rfloor$ and $s_N=k_N/N$. Since $s_N\to s>0$,
$k_N\to\infty$, $m^{N,*}\to m^*$, and $g_{N,k_N}\to0$,
it follows from \eqref{eq:impact-at-mean} and
\eqref{eq:finite-impact-expansion} that
\[
 F_{N,k_N}(M)\longrightarrow F_s(M)<-\delta.
\]
The strict inequality ensures that, for all sufficiently large
$N$, a coalition of $k_N$ players can produce the same
displacement $M$ while gaining more than $\delta$ per member.
By Proposition~\ref{prop:finite-prescribed-impact}, this holds
under all three blocking criteria.

Since a coalition of $k_N$ players can block, the largest
protected coalition size is at most $k_N-1$. Consequently,
\[
 \limsup_{N\to\infty}R_N^\delta
 \leq\lim_{N\to\infty}\frac{k_N-1}{N}=s.
\]
As this inequality holds for every mass $s$ admitting a
continuum block and $R_N^\delta\leq1$, we obtain
\[
 \limsup_{N\to\infty}R_N^\delta
 \leq\min\bigl\{1,\inf\{s\in(0,1]:G(s)>\delta\}\bigr\}=R^\delta.
\]

Proposition~\ref{prop:continuum-radius-continuity}, quoted from
\cite[Proposition~3.3]{CohenI}, now gives the stated continuity
conditions. In particular, at each point of left continuity, the
upper and lower bounds agree.
\end{proof}

\subsection{Proof of displacement convergence}
\label{subsec:finite-mean-impact}
We next compare the displacements of the mean in the two games.
Recall from \eqref{eq:finite-impact-expansion} that the contribution
of the fluctuations vanishes as $N$ tends to infinity. The factor
$1-1/k$ in the linear term, however, persists when we keep the
coalition size $k$ fixed.

\begin{proof}[Proof of Theorem~\ref{thm:finite-mean-impact}]
We first consider zero tolerance and compare the maximal
displacements in a given direction. We then use this comparison to
study vanishing tolerances. Finally, for a fixed positive tolerance,
we obtain the upper bound by slightly decreasing the tolerance in
the continuum game.

For part~\textup{(i)}, fix $s=k/N\in(0,\kappa]$ and $e\in\mathcal H$ with $\|e\|_C=1$ and
put $A_s(e)=\mathfrak a(e,e)-\lambda_s$. By the assumption on
$\kappa$, $A_s(e)\geq\min_{[0,\kappa]}p_r>0$. For each $t\geq0$,
the smaller of the two costs corresponding to $M=\pm te$ is
$A_s(e)t^2/(2s^2)-L_{N,k}(e)t-g_{N,k}$, where
$L_{N,k}(e)=|c_r|(1-1/k)|\mathfrak b(m^{N,*},e)|$.
If we omit $g_{N,k}$, the supremum of $t$ for which this cost is
negative is $2s^2L_{N,k}(e)/A_s(e)$, with the convention that the
supremum is zero when $L_{N,k}(e)=0$. By the quadratic formula and
$\sqrt{u^2+v}\leq u+\sqrt v$ for $u,v\geq0$, the contribution of
$g_{N,k}$ increases this supremum by at most
$s\sqrt{2g_{N,k}/A_s(e)}\leq C_\kappa s^2/N$.
By \eqref{eq:finite-tracking-coefficient-convergence}, replacing
$m^{N,*}$ by $m^*$ introduces an additional error of at most
$C_\kappa s^2/N$. Both estimates are uniform in $e$. Taking the
supremum over $e$ and applying \eqref{eq:impact-ray} in
\trackingcase{different} proves the first estimate in
\eqref{eq:finite-impact-margin}. In the other two cases,
$L_{N,k}(e)=0$ and $d(s)=0$ throughout this range.

To obtain the estimate for $D_N^0(\kappa)$, recall from
Theorem~\ref{thm:continuum-mean-impact} that $d$ is Lipschitz on
$[0,\kappa]$ and $d(0)=0$. Hence replacing $s$ by
$\lfloor Ns\rfloor/N$ changes $d(s)$ by $O_\kappa(1/N)$.
Moreover, $d(s)=O_\kappa(s^2)$ by \eqref{eq:impact-ray} and the
positive lower bound on $p_r$. Thus, on the positive grid points,
$d(s)/k=O_\kappa(s/N)$. Together with the first estimate, these
bounds give the second assertion of \eqref{eq:finite-impact-margin}.

Finally, as $s\downarrow0$, we have
$A_s(e)=\mathfrak a(e,e)(1+O(s))$ uniformly in $e$ by the
Rayleigh bound. In \trackingcase{different}, the continuum formula
therefore gives $d(s)=K_*s^2+O(s^3)$. Substitution in the first
estimate of \eqref{eq:finite-impact-margin} yields
\eqref{eq:finite-impact-mesoscopic}.

We turn to part~\textup{(ii)}. The case $\kappa=0$ is immediate.
Fix $s\in(0,\kappa]$ and a displacement $M$ induced by a continuum
block at zero tolerance. Then $F_s(M)<0$. Taking
$k=\lfloor Ns\rfloor$ in \eqref{eq:finite-impact-expansion} and
using $m^{N,*}\to m^*$, we get $F_{N,k}(M)\to F_s(M)$. Since
$\delta_N\to0$, this implies $F_{N,k}(M)<-\delta_N$ for all
sufficiently large $N$. Taking the supremum over all such $M$ and
$s$ gives the lower bound on the limit inferior, including when
$D(\kappa)=+\infty$.

For the upper bound, if $p_r$ is strictly positive on $[0,\kappa]$,
the result follows from part~\textup{(i)} and $D_N^{\delta_N}\leq D_N^0$.
If $p_r(s)\leq0$ for some $s\in(0,\kappa]$ in
\trackingcase{different}, Theorem~\ref{thm:continuum-mean-impact}
gives $d(s)=+\infty$ and hence $D(\kappa)=+\infty$. In this case
the lower bound suffices.

When $r=0$ both quantities vanish. In \trackingcase{equal}, i.e.,
when $r>0$ and either $r=1$ or $m^*\equiv0$, we have $D(\kappa)=+\infty$
above the continuum radius, so the lower bound again suffices.
At or below the continuum radius, $D(\kappa)=0$, and
Corollary~\ref{cor:finite-subcritical-gain} bounds the average gain
by $C/N^2$. Since $N^2\delta_N\to\infty$ in this case, for all sufficiently
large $N$ no coalition of mass at most $\kappa$ can block.
Thus $D_N^{\delta_N}(\kappa)=0$ eventually, including at the endpoint.

For part~\textup{(iii)}, fix a continuum block with
$F_s(M)<-\delta$ and $0<s\leq\kappa$. As in part~\textup{(ii)},
taking $k=\lfloor Ns\rfloor$ in \eqref{eq:finite-impact-expansion}
gives $F_{N,k}(M)<-\delta$ for all sufficiently large $N$. This
proves the lower bound. For the upper bound, fix a finite
$\delta$-block with $s=k/N\leq\kappa$. By part~\textup{(i)} and
the continuum bound on $d(s)$, its displacement $M$ satisfies
$\|M\|_C\leq d_N^0(s)\leq C_\kappa s^2$. Subtracting the two
expressions for the minimal average cost change, we obtain
\[
 |F_{N,k}(M)-F_s(M)|
 \leq C\,(N^{-1}+k^{-1})\|M\|_C+g_{N,k}\leq C_\kappa/N,
\]
where we used $\|m^{N,*}-m^*\|_{H^1}=O(1/N)$ and
\eqref{eq:finite-impact-noise}. Hence, for any fixed
$0<\epsilon<\delta$ and all sufficiently large $N$, we have
$F_s(M)<-(\delta-\epsilon)$ uniformly over these blocks.
Taking suprema first, then the limit superior as $N\to\infty$,
and finally letting $\epsilon\downarrow0$, we obtain the stated
upper bound.
\end{proof}

The following observation explains the role of the tolerance at
the endpoint. Suppose that \trackingcase{equal} holds and that
$s=k/N$ satisfies $p_r(s)=0$ and $g_{N,k}>0$. For all sufficiently
large $N$, the linear term in \eqref{eq:finite-impact-expansion}
vanishes. For every displacement along a lowest eigenfunction,
the minimal average cost change in the finite game is then
$-g_{N,k}<0$, whereas the corresponding cost change in the
continuum game is zero. Thus a strictly positive gain due to
fluctuations, however small, allows arbitrarily large displacements
in that direction at zero tolerance.

\begin{proof}[Proof of Corollary~\ref{cor:realized-impact}]
Fix a $\delta$-block by a coalition $S$ of size $k$ and put
$s=k/N\leq\kappa$. We use the cost decomposition
$\overline\Delta_S^N=\Delta_{\rm det}+\Delta_{\rm c}$ in
\eqref{eq:finite-coalition-quadratic-expansion}. For $i\in S$, let
$h^{N,i}$ and $Z^{N,i}$ be the control and state increments, with
expectations $u^{N,i}$ and $z^{N,i}$, respectively. The displacement
of the expected empirical mean is $M=s\bar z$, where
$\bar z=k^{-1}\sum_{i\in S}z^{N,i}$. Recall that
$p_r(s)=\Lambda_0-\lambda_s=\Lambda_0-\gamma(2rs-r^2s^2)$ and that
$\eta_\kappa:=\min_{[0,\kappa]}p_r>0$ by hypothesis.
For the private energy $\mathcal E$ defined in
\eqref{eq:finite-private-energy}, the minimum-energy formula
\eqref{eq:energy-form-diagonal-interpretation}, Jensen's inequality,
and Lemma~\ref{lem:generalized-spectrum} give, in turn,
\[
 \frac1k\sum_{i\in S}\mathcal E(u^{N,i},z^{N,i})
 \geq\frac1k\sum_{i\in S}\mathfrak a(z^{N,i},z^{N,i})
 \geq\mathfrak a(\bar z,\bar z)\geq\Lambda_0\|\bar z\|_C^2.
\]
Thus, using the uniform bound on $\|m^{N,*}\|_C$
that follows from
\eqref{eq:finite-tracking-coefficient-convergence}
and \textup{(\ref{ass:A1})}
and completing the square, we bound the contribution of the mean increments by
\begin{align*}
 \Delta_{\rm det}
 &=\frac1{2k}\sum_{i\in S}\mathcal E(u^{N,i},z^{N,i})
   -\frac{\lambda_s}{2}\|\bar z\|_C^2
   +c_r(1-1/k)\mathfrak b(m^{N,*},M)\\
 &\geq\frac{\eta_\kappa}{2s^2}\|M\|_C^2-C\|M\|_C
 \geq-C_\kappa s^2.
\end{align*}

Set $v^2=k^{-1}\sum_{i\in S}\|h^{N,i}-\E h^{N,i}\|_{\mathcal A}^2$.
For the centered contribution, \eqref{eq:finite-coalition-linear-bound},
\eqref{eq:finite-coalition-hessian-bound} and the Cauchy--Schwarz
inequality give
\[
 \Delta_{\rm c}\geq\frac{r_0}{4}v^2-C\frac{s}{N}v
 \geq\frac{r_0}{8}v^2-C'\frac{s^2}{N^2}.
\]
Since
$\Delta_{\rm det}+\Delta_{\rm c}=\overline\Delta_S^N<-\delta\leq0$,
we obtain $v\leq C_\kappa s$ uniformly in $\delta$.

Let $U=\overline X^{N,\mathrm{dev}}-\overline X^{N,*}
=N^{-1}\sum_{i\in S}Z^{N,i}$, so that $\E U=M$.
By \eqref{eq:tracking-state-variation}, the centered state increment
is driven by the centered control increment. Hence
$\E\|Z^{N,i}-z^{N,i}\|_C^2\leq C\|h^{N,i}-u^{N,i}\|_{\mathcal A}^2$.
Expanding the square and using independence of the private inputs,
we obtain
\[
 \begin{aligned}
 0\leq \E\|U\|_C^2-\|M\|_C^2&=\E\|U-M\|_C^2=
 \E\left\|N^{-1}\sum_{i\in S}(Z^{N,i}-\E Z^{N,i})\right\|_C^2\\
 &=N^{-2}\sum_{i\in S}\E\|Z^{N,i}-\E Z^{N,i}\|_C^2
 \leq C k v^2/N^2\leq C_\kappa s^4/k.
 \end{aligned}
\]
It follows that
$\|M\|_C\leq(\E\|U\|_C^2)^{1/2}\leq\|M\|_C+C_\kappa s^2/\sqrt k$.
Taking suprema over the same set
of $\delta$-blocks gives the desired estimate, uniformly in $\delta$.
At zero tolerance, combining this bound with
\eqref{eq:finite-impact-margin} gives
\[
 \widehat d_N(s)=(1-1/k)d(s)+O_\kappa(s^2/\sqrt k).
\]
If $s\to s_0>0$, then $k\to\infty$ and continuity of $d$ gives
$\widehat d_N(s)\to d(s_0)$. In \trackingcase{different}, if
$k\to\infty$ and $s\to0$, dividing by $s^2$ gives the second limit
since $d(s)/s^2\to K_*$.
\end{proof}

\begingroup
\footnotesize
\bibliographystyle{plain}
\bibliography{reference}
\endgroup
\end{document}